\documentclass[10pt]{article}
\usepackage[margin=1.04in]{geometry}
\usepackage{amsmath,amssymb,amsthm}
\usepackage{microtype}
\usepackage[hidelinks]{hyperref}

\numberwithin{equation}{section}
\newtheorem{theorem}{Theorem}[section]
\newtheorem{lemma}[theorem]{Lemma}
\newtheorem{definition}[theorem]{Definition}

\newtheorem{proposition}[theorem]{Proposition}

\newcommand{\E}{\mathbb E}
\newcommand{\F}{\mathcal F}

\newcommand{\LL}{L^2_{\mathbb F}}
\newcommand{\ip}[2]{(#1,#2)}
\newcommand{\en}{E_a}
\newcommand{\X}{\mathcal X}
\newcommand{\St}{\mathcal S}
\newcommand{\wh}{\widehat}
\newcommand{\tF}{\widetilde f}

\newcommand{\trzero}[1]{%
  \begin{cases}
    #1(0,t)=0 & \text{if }0\leq\alpha<1,\\
    (x^\alpha #1_x)(0,t)=0 & \text{if }1\leq\alpha<2
  \end{cases}}

\allowdisplaybreaks[2]
\def\ns{\noalign{\medskip}}
\def\ds{\displaystyle}

\def\ms{\medskip}

\title{Null Controllability for One-Dimensional\\
Semilinear Stochastic Degenerate Parabolic Equations\thanks{This work was partially supported by the National Key R\&D Program of China under grant 2023YFA1009002 and the National Natural Science Foundation of China under grant 12401579}}
\author{Yongyi Yu\thanks{School of Mathematics, Jilin University, Changchun, Jilin 130012, China. E-mail address: yuyy122@jlu.edu.cn}\quad and\quad Muming Zhang\thanks{ School of Mathematics and Statistics,
 Northeast Normal University, Changchun 130024, China. E-mail address:
zhangmm352@nenu.edu.cn. \ms }}
\date{}

\begin{document}
\maketitle

\begin{abstract}
In this paper, we study the global null controllability of forward
and backward semilinear stochastic degenerate parabolic equations.
Under suitable global Lipschitz conditions on the nonlinearities,
we establish the null controllability of both systems in any given
time $T>0$. For the forward equation, two controls are employed,
one acting locally in the drift term and the other acting globally
in the diffusion term, while only one local
control acting in the drift term is required for the backward equation. 
The key ingredient
is a new global Carleman estimate with an additional estimate for
the initial value. Based on this estimate, we derive weighted
estimates for the controls and the corresponding solutions of
the linear systems. Finally, the desired null controllability results are
obtained by means of the Banach fixed point theorem.
\end{abstract}

{\bf Keywords:} 
stochastic degenerate parabolic equation, 
null controllability, Carleman estimate.

\ms

{\bf MSC 2020:}
 93B05, 93B07.

\section{Introduction}\label{sec:intro}

The main purpose of this paper is to investigate the global null
controllability of forward and backward semilinear stochastic
degenerate parabolic equations with diffusion coefficient
$a(x)=x^\alpha$, where $0\leq\alpha<2$. Let $T>0$, $G=(0,1)$
and $Q=G\times(0,T)$. For the forward equation, our aim is to
drive the solution to zero at time $T$ by means of suitable 
controls. For the backward equation, we seek a control
such that the corresponding solution vanishes at time $t=0$.

In recent years, control problems for degenerate parabolic equations
have received more and more attention. One of the main features of
such equations is that the boundary conditions at the degenerate
point depend on the degree of degeneracy of the diffusion coefficient.
For $a(x)=x^\alpha$, the case $\alpha=0$ corresponds to
the classical heat equation, while for $0<\alpha<2$,
the diffusion coefficient degenerates at $x=0$.
According to the integrability of $1/a(x)$ near $x=0$,
one distinguishes between the weakly degenerate case
$(0<\alpha<1)$ and the strongly degenerate case
$(1\leq\alpha<2)$.
The controllability of degenerate parabolic equations in both cases
has been extensively studied in the deterministic setting.
For instance, \cite{CF2006} proved
the null controllability of semilinear degenerate parabolic
equations with nonlinearities involving spatial derivatives.
In \cite{CMV2008}, the authors derived
global Carleman estimates for a class of degenerate parabolic
operators and applied them to the null controllability of
both weakly and strongly degenerate parabolic equations.

Compared with the deterministic case, much less is known
about the controllability of stochastic degenerate parabolic
equations. By means of global Carleman estimates and a duality
argument,  the null controllability of forward and backward linear stochastic
parabolic equations was established in \cite{TZ2009}. 
For further results on the controllability of stochastic
parabolic and wave equations, we refer to
\cite{LiLiaoLu2026, LiaoLu2024, Lu2011, LuWang2026b}
and the references therein.

For stochastic degenerate parabolic
equations, global
Carleman estimates for both forward and backward equations
were derived in \cite{liu-yu} and applied to the insensitizing
control problem.
The null controllability of forward stochastic
degenerate parabolic equations with gradient and convection
terms was studied in \cite{WCW2020} and \cite{YW2025},
respectively.  More recently, the null controllability of
both forward and backward linear stochastic degenerate
parabolic equations was proved in \cite{BFKM}.
For other related results, we refer to
\cite{CW2024,LWYZ2026,YZ2023,YZhao2023}.

Most of the existing results on the null controllability of
stochastic parabolic equations are concerned with linear
equations. In the nonlinear case, one of the main difficulties
lies in the lack of compactness of the corresponding Sobolev
embeddings in the stochastic setting, which makes it difficult
to apply the Schauder fixed point theorem directly.

For semilinear stochastic parabolic equations, \cite{hlp}
proved the global null controllability of forward and backward
semilinear stochastic heat equations with globally Lipschitz
nonlinearities by combining Carleman estimates with the Banach
fixed point theorem.
A global null
controllability result for both forward and backward stochastic
semilinear complex Ginzburg--Landau equations was established in \cite{ZGY2026},
and \cite{ZXL2026} studied the global null
controllability of forward and backward semilinear stochastic
parabolic equations with nonlinearities depending on the
state and its spatial gradient.
Further results on the controllability of nonlinear stochastic
parabolic equations can be found in \cite{HLP2022,HLP2026,ZGY2025}
and, in the semi-discrete setting, in \cite{LPP2026,WZ2025}.

In this paper, we are concerned with the global null controllability
of forward and backward semilinear stochastic degenerate parabolic
equations. There are two main difficulties in establishing the global null
controllability of such equations. The first one
arises from the degeneracy of the diffusion coefficient at $x=0$ when $\alpha>0$.
More precisely, the factor $x^{2-\alpha}$ in the Carleman estimate
leads to the singular weight $x^{\alpha-2}$ in the corresponding
estimate for the source term, which prevents us from directly
applying the Banach fixed point theorem. The second one concerns
the dependence of the nonlinear term $\widetilde f$ on the diffusion
component $Z$ in the backward equation. Since the duality argument
alone does not provide the required estimate for $Z$, an additional
weighted energy estimate is needed.

We first introduce some notation and function spaces used throughout
this paper.
Let $G_0$ be a nonempty open subset of $G$. Choose two
intervals $G_1=(x_1,x_2)$ and $G_2=(x_3,x_4)$ such that
\begin{eqnarray*}
\begin{array}{ll}
 G_1\Subset G_2\Subset G_0,\qquad  0<x_3<x_1<x_2<x_4<1.
\end{array}
\end{eqnarray*}
Write $Q_i=G_i\times(0,T)$ for $i=0,1,2$.
We use $\chi_{G_i}$ for the characteristic function of $G_i$.
Let $\left(\Omega, \mathcal{F}, \{\mathcal{F}_t\}_{t\geq 0},
\mathbb{P}\right)$ be a complete filtered probability space, on
which a one-dimensional standard Brownian motion $\{W(t)\}_{t\geq
0}$ is defined, so that $\mathbb F=\{\mathcal{F}_t\}_{t\geq 0}$ is the
natural filtration generated by $W(\cdot)$, augmented by all $\mathbb{P}$-null sets in $\mathcal{F}$.
Let $\mathcal P$ denote the progressive sigma-field on
$\Omega\times[0,T]$. For a separable Hilbert space $X$, we use
$L^2_{\F_t}(\Omega;X)$ for square-integrable $\F_t$-measurable random
variables and $\LL(0,T;X)$ for progressively measurable processes
with finite squared norm
$||u||_{\LL(0,T;X)}^2=\E\int_0^T||u(t)||_X^2{\rm d}t.$
The space $\LL(\Omega;C([0,T];X))$ consists of adapted continuous
processes satisfying $\E\sup\limits_{0\leq t\leq T}||u(t)||_X^2<\infty$
(see \cite[Section~2.6]{LZ1}).

Write $H=L^2(G)$ with inner product $(\cdot,\cdot)$ and norm
$||\cdot||$. For a process $u$ we write $u(t)=u(\cdot,t)$.
We shall use the spaces
\begin{eqnarray*}
\begin{array}{ll}
 H_t=L^2_{\F_t}(\Omega;H),\qquad  \X=\LL(0,T;H),
 \qquad \X_i=\LL(0,T;L^2(G_i))\quad(i=0,1,2).
\end{array}
\end{eqnarray*}
Put
\begin{eqnarray*}
\begin{array}{ll}
 &\mathcal H=\LL(\Omega;C([0,T];L^2(G)))\cap\LL(0,T;H^1_\alpha(0,1)),\\\ns
&\ds ||y||_{\mathcal H}^2=\E\sup_{0\leq t\leq T}||y(t)||^2
       +\E\iint_Q a|y_x|^2{\rm d}x{\rm d}t.
\end{array}
\end{eqnarray*}
The definition of the weighted Sobolev space $H^1_\alpha(0,1)$
and the variational formulation of the boundary condition at
$x=0$ will be given in Section~\ref{sec:prelim}.

We consider the forward stochastic degenerate parabolic equation
\begin{eqnarray}\label{1a}
\left\{
\begin{array}{ll}
{\rm d}y-(x^\alpha y_x)_x{\rm d}t=(f(t,x,y)+\chi_{G_0}u_1){\rm d}t
   +(g(t,x,y)+u_2){\rm d}W(t) &\text{ in }Q,\\\ns
\left\{
\begin{array}{ll}
y(0,t)=0 &\mbox{ if }0\leq\alpha<1,\\ \ns\ds
\big(x^\alpha y_x\big)(0,t)=0 &\mbox{ if }1\leq\alpha<2
\end{array}
\right.
&\mbox{ on }(0, T),\\ \ns\ds
 y(1,t)=0 &\text{ on }(0,T),\\\ns\ds
 y(x,0)=y_0(x) &\text{ in }(0,1),
 \end{array}
\right.
\end{eqnarray}
where $y$ is the state variable, the couple $(u_1,u_2)$ is the control and $y_0$ is the initial data.
For the backward problem, we consider the system
\begin{eqnarray}\label{1b}
\left\{
\begin{array}{ll}
  {\rm d}z+(x^\alpha z_x)_x{\rm d}t=(\tF(t,x,z,Z)+\chi_{G_0}v_1){\rm d}t+Z{\rm d}W(t)
&\text{ in }Q,\\\ns\ds
\left\{\begin{array}{ll}
z(0,t)=0 &\mbox{ if }0\leq\alpha<1,\\ \ns\ds
\big(x^\alpha z_x\big)(0,t)=0 &\mbox{ if }1\leq\alpha<2
\end{array}
\right.
&\mbox{ on }(0, T),\\ \ns\ds
 z(1,t)=0 &\text{ on }(0,T),\\\ns\ds
 z(x,T)=z_T(x) &\text{ in }(0,1),
\end{array}
\right.
\end{eqnarray}
where $(z,Z)$ is the state variable, $v_1$ is the control and $z_T$ is the final data.

Throughout this paper, we assume that for any $z,Z\in L^2(G)$, the functions
$f(\cdot,\cdot,\cdot,z)$, $g(\cdot,\cdot,\cdot,z)$ and
$\widetilde f(\cdot,\cdot,\cdot,z,Z)$ are progressively measurable
$L^2(G)$-valued stochastic processes.

We suppress the dependence on $\omega$ whenever no confusion
can arise. For $p,q\in H$, we write
$$
 f(p)(\omega,t,x)=f(\omega,t,x,p(x)),\qquad
 \tF(p,q)(\omega,t,x)=\tF(\omega,t,x,p(x),q(x)),
$$
and use the same convention for $g$. For each $p,q\in H$,
we assume that $f(p)$, $g(p)$ and $\tF(p,q)$ are progressively
measurable $H$-valued processes. For processes $p$ and $q$,
the same notation denotes pointwise substitution at $(\omega,t,x)$.

Furthermore, we assume that there exist positive constants
$L_f$, $L_g$ and $L_b$ such that, for almost every
$(\omega,t,x)\in\Omega\times[0,T]\times G$ and all
$\xi_1,\xi_2,\zeta_1,\zeta_2\in\mathbb R$, 
\begin{eqnarray*}
\renewcommand{\arraystretch}{1.35}
\begin{array}{ll}
{\bf (H_1)} &
 |f(\omega,t,x,\xi_1)-f(\omega,t,x,\xi_2)|
 \leq L_f|\xi_1-\xi_2|,\qquad f(\omega,t,x,0)=0,\\\ns
{\bf (H_2)} &
 |g(\omega,t,x,\xi_1)-g(\omega,t,x,\xi_2)|
 \leq L_g|\xi_1-\xi_2|,\qquad g(\cdot,\cdot,\cdot,0)\in\LL(0,T;L^2(G)),\\\ns
{\bf (H_3)} &
 |\widetilde f(\omega,t,x,\xi_1,\zeta_1)
 -\widetilde f(\omega,t,x,\xi_2,\zeta_2)|
 \leq L_b(|\xi_1-\xi_2|+|\zeta_1-\zeta_2|),\qquad \widetilde f(\omega,t,x,0,0)=0.
\end{array}
\end{eqnarray*}

We define null controllability for the two systems as follows.
\begin{definition}\label{D1}
The system \eqref{1a} is called null controllable at time $T>0$ if for
any $y_0\in L^2(G)$,
there exist controls $(u_1,u_2)\in\X_0\times\X$ such that the
corresponding solution $y\in\mathcal H$ satisfies
$y(T)=0$ in $L^2(G)$, $\mathbb P$-a.s.
\end{definition}

\begin{definition}\label{D2}
The system \eqref{1b} is called null controllable at time $T>0$ if for
any  $z_T\in L^2_{\mathcal F_T}(\Omega; L^2(G))$,
there exists a control $v_1\in\X_0$ such that the corresponding solution
$(z,Z)\in\mathcal H\times\X$ satisfies $z(0)=0$ in $L^2(G)$, $\mathbb P$-a.s.
\end{definition}

Our main results are stated below.
\begin{theorem}\label{thm:forward}
Assume that ${\bf (H_1)}$ and ${\bf (H_2)}$ hold.
Then for every $T>0$, system \eqref{1a} is null controllable
in the sense of Definition {\rm\ref{D1}}.
\end{theorem}

\begin{theorem}\label{thm:backward}
Assume that ${\bf (H_3)}$ holds. Then for every $T>0$,
system \eqref{1b} is null controllable in the sense of Definition  {\rm\ref{D2}}.
\end{theorem}

Our first contribution is to establish a global Carleman estimate
which is applicable to the null controllability of semilinear
stochastic degenerate parabolic equations. The main difficulty
lies in the fact that the factor $x^{2-\alpha}$ in the usual
Carleman estimate vanishes at the degenerate point, which leads
to a singular weight in the corresponding estimate for the source
term. To overcome this difficulty, we establish a weighted
interpolation inequality and make use of the weighted gradient
term to recover an additional term of order $\rho^2$, where $\rho(t)=\lambda\gamma(t)$ and $\gamma$ is defined in Section~\ref{sec:carleman}. In this way, the coefficient $\rho^3 x^{2-\alpha}$ is supplemented by an additional term of order $\rho^2$, yielding $\rho^2(1+\rho x^{2-\alpha})$, which is strictly positive even at the degenerate point. Meanwhile, by introducing a correction term
in the time-dependent part of the weight function, we obtain
an estimate for the initial value in $L^2(G)$ without imposing
any additional weighted integrability condition on the initial
datum.

Our second contribution is to establish a weighted energy estimate
for the diffusion component $Z$. The difficulty lies in the fact
that the duality argument only provides weighted estimates for
the state and the control, whereas the nonlinear term
$\widetilde f$ depends on both $z$ and $Z$. Moreover, the spatial
derivatives of the weight function appearing in It\^o's formula
give rise to additional terms which cannot be directly controlled
by the available estimates. To overcome this difficulty, we
construct a multiplier incorporating the factor
$(1+\wh \rho x^{2-\alpha})^{-1}$, which enables us to control these
additional terms by the weighted energy of the state. The resulting
estimate for $Z$ is compatible with the weighted space of source
terms and allows us to establish the contraction property of the
corresponding nonlinear mapping.

The remainder of this paper is organized as follows.
In Section~\ref{sec:prelim}, we introduce some preliminaries and
establish the well-posedness of the systems.
Section~\ref{sec:carleman} is devoted to establishing a global
Carleman estimate for the backward stochastic degenerate parabolic
equation. In Section~\ref{sec:linear-control}, we establish the null
controllability of the corresponding linear systems and derive
weighted estimates for the controls and the solutions. Finally,
in Section~\ref{sec:nonlinear}, we prove our main results by means
of the Banach fixed point theorem.

\section{Preliminaries and well-posedness}\label{sec:prelim}

In this section, we introduce the weighted Sobolev space
$H^1_\alpha(0,1)$ and the associated degenerate diffusion operator,
and establish a weighted interpolation inequality. Some energy
estimates and a duality identity are derived for the linear equations.
Finally, the well-posedness of systems \eqref{1a} and \eqref{1b}
is established for given admissible controls.

For $0\leq\alpha<1$, set
\begin{eqnarray*}
&&H^1 _\alpha(0,1)=\Big\{\ y\in L^2(0,1)\ \Big|\  y\mbox{ is absolutely continuous in }[0,1],\\
&&\quad\quad\quad\quad\quad\quad\quad\quad\quad\quad\quad\quad
x^{\frac{\alpha}{2}}y_x\in L^2(0, 1)\mbox{ and }y(0)=y(1)=0\  \Big\}.
\end{eqnarray*}
For $1\leq\alpha<2$, set
\begin{eqnarray*}
&&H^1_\alpha(0,1)=\Big\{\ y\in L^2(0,1)\ \Big|\  y\mbox{ is locally absolutely continuous in }(0,1],\\
&&\quad\quad\quad\quad\quad\quad\quad\quad\quad\quad\quad\quad
x^{\frac{\alpha}{2}}y_x\in L^2(0, 1)\mbox{ and }y(1)=0\  \Big\}.
\end{eqnarray*}

Write $V=H^1_\alpha(0,1)$ and let $V^*$ denote its dual with pivot
space $H$. For $u,v\in V$, define
\begin{eqnarray*}
\begin{array}{ll}
 &\ds \varrho(u,v)=\int_G au_xv_x{\rm d}x.
\end{array}
\end{eqnarray*}
Set $\en(v)=\varrho(v,v)$ and equip $V$ with the norm defined by
\begin{eqnarray*}
\begin{array}{ll}
 &\ds ||v||_V^2=||v||^2+\en(v).
\end{array}
\end{eqnarray*}

Define the degenerate elliptic operator $L:D(L)\subset H\to H$
by $Lu=(au_x)_x$, where
\begin{eqnarray*}
\begin{array}{ll}
 &\ds D(L)=\{u\in V\mid au_x\in H^1(G)\}.
\end{array}
\end{eqnarray*}
We also denote by $L$ its extension from $V$ to $V^*$
defined by
\begin{eqnarray*}
\begin{array}{ll}
 \ds \langle Lu,v\rangle_{V^*,V}=-\varrho(u,v),
 \qquad u,v\in V.
\end{array}
\end{eqnarray*}

We recall some basic properties of the operator $L$ and
establish a weighted interpolation inequality which will play
an important role in the proof of the Carleman estimate.

\begin{lemma}\label{lem:form}
The form $\varrho$ with domain $V$ is densely defined and closed
on $H$, and is coercive on $V$. The associated operator $-L$
is positive and self-adjoint. Moreover, $V$ is compactly embedded
in $H$ and $(au_x)(0)=0$ for any $u\in D(L)$ when $1\leq\alpha<2$.
For any $v\in V$, we have
\begin{equation}\label{eq:spatial-interpolation}
 ||v||^2\leq 2\left(\int_G a|v_x|^2{\rm d}x\right)^{1/2}
                 \left(\int_G x^{2-\alpha}|v|^2{\rm d}x\right)^{1/2}.
\end{equation}
Consequently, for any $s>0$,
\begin{equation}\label{eq:parameter-interpolation}
 s^2||v||^2\leq \int_G (sa|v_x|^2+s^3x^{2-\alpha}|v|^2){\rm d}x.
\end{equation}
\end{lemma}

\noindent{\bf Proof.}
For the properties of the operator $L$ and the compact embedding
of $V$ into $H$, we refer to
\cite[Section~2.2 and Proposition~2.1]{CMV2008} and
\cite[Theorem~4.1]{CF2006}, respectively.

By the weighted Poincar\'e inequality
(see the proof of \cite[Theorem~4.1]{CF2006}), we have
\begin{equation}\label{eq:poincare}
 \|v\|^2\leq\frac{1}{2-\alpha}
 \int_G a|v_x|^2{\rm d}x,\quad v\in V.
\end{equation}
Thus, $\varrho$ is coercive on $V$. It is closed since $V$
is complete with respect to the form norm $\|\cdot\|_V$.

It remains to prove \eqref{eq:spatial-interpolation} and
\eqref{eq:parameter-interpolation}.
By the definition of $V$ for $0\leq\alpha<1$ and
\cite[Lemma~3.5]{CMV2008} for $1\leq\alpha<2$, we get
\begin{equation}\label{eq:left-limit}
 \lim_{x\to0^+}x|v(x)|^2=0.
\end{equation}
Integrating by parts and using the Cauchy--Schwarz inequality yield
\begin{eqnarray*}
\begin{array}{ll}
 \ds \int_G|v|^2{\rm d}x
 =-2\int_G xvv_x{\rm d}x
 =-2\int_G x^{\frac{\alpha}{2}}v_x
 x^{1-\frac{\alpha}{2}}v{\rm d}x
 \leq2\left(\int_G a|v_x|^2{\rm d}x\right)^{1/2}
 \left(\int_G x^{2-\alpha}|v|^2{\rm d}x\right)^{1/2}.
\end{array}
\end{eqnarray*}
This proves \eqref{eq:spatial-interpolation}.
Furthermore, by Young's inequality, 
\begin{eqnarray*}
\begin{array}{ll}
 \ds s^2\|v\|^2
 \leq 2\left(\int_G sa|v_x|^2{\rm d}x\right)^{1/2}
 \left(\int_G s^3x^{2-\alpha}|v|^2{\rm d}x\right)^{1/2}
 \leq\int_G
 \left(sa|v_x|^2+s^3x^{2-\alpha}|v|^2\right){\rm d}x.
\end{array}
\end{eqnarray*}
This completes the proof.
\hfill$\Box$

\ms

For the well-posedness and duality results below, we consider
the following linear forward equation
\begin{eqnarray}\label{eq:linear-forward-prelim}
\left\{
\begin{array}{ll}
{\rm d}y-(x^\alpha y_x)_x{\rm d}t=F{\rm d}t
   +\Phi{\rm d}W(t) &\text{ in }Q,\\\ns
\left\{
\begin{array}{ll}
y(0,t)=0 &\mbox{ if }0\leq\alpha<1,\\ \ns\ds
\big(x^\alpha y_x\big)(0,t)=0 &\mbox{ if }1\leq\alpha<2
\end{array}
\right.
&\mbox{ on }(0, T),\\ \ns\ds
 y(1,t)=0 &\text{ on }(0,T),\\\ns\ds
 y(x,0)=y_0(x) &\text{ in }(0,1),
 \end{array}
\right.
\end{eqnarray}
and the corresponding backward adjoint with a source term
\begin{eqnarray}\label{eq:linear-backward-prelim}
\left\{
\begin{array}{ll}
{\rm d}z+(x^\alpha z_x)_x{\rm d}t=\Xi{\rm d}t
   +Z{\rm d}W(t) &\text{ in }Q,\\\ns
\left\{
\begin{array}{ll}
z(0,t)=0 &\mbox{ if }0\leq\alpha<1,\\ \ns\ds
\big(x^\alpha z_x\big)(0,t)=0 &\mbox{ if }1\leq\alpha<2
\end{array}
\right.
&\mbox{ on }(0, T),\\ \ns\ds
 z(1,t)=0 &\text{ on }(0,T),\\\ns\ds
 z(x,T)=z_T(x) &\text{ in }(0,1),
 \end{array}
\right.
\end{eqnarray}
An  $H$-valued solution $y\in\mathcal H$ of
\eqref{eq:linear-forward-prelim} is understood in the variational
sense, that is, for any $v\in V$ and $t\in[0,T]$, the following
identity holds $\mathbb P$-a.s.
\begin{equation}\label{eq:weak-forward}
 \ip{y(t)}{v}=\ip{y_0}{v}
   +\int_0^t\bigl(\ip{F}{v}-\varrho(y,v)\bigr){\rm d}s
   +\int_0^t\ip{\Phi}{v}{\rm d}W(s).
\end{equation}
For \eqref{eq:linear-backward-prelim} the corresponding identity is
\begin{equation}\label{eq:weak-backward}
 \ip{z(t)}{v}=\ip{z_T}{v}
   -\int_t^T\bigl(\ip{\Xi}{v}+\varrho(z,v)\bigr){\rm d}s
   -\int_t^T\ip{Z}{v}{\rm d}W(s).
\end{equation}
The same identities with the corresponding right-hand sides define
solutions of \eqref{1a} and \eqref{1b}.

\begin{lemma}\label{lem:linear}
For any $y_0\in H$ and $F,\Phi\in\X$, \eqref{eq:linear-forward-prelim} admits a unique solution
$y\in\mathcal H$ satisfying
\begin{equation}\label{eq:well-f}
 ||y||_{\mathcal H}^2
 \leq C\bigl(||y_0||^2+||F||_{\X}^2+||\Phi||_{\X}^2\bigr).
\end{equation}
For any $z_T\in H_T$ and $\Xi\in\X$, \eqref{eq:linear-backward-prelim} admits a unique solution
$(z,Z)\in\mathcal H\times\X$ satisfying
\begin{equation}\label{eq:well-b}
 ||z||_{\mathcal H}^2+||Z||_{\X}^2
 \leq C\bigl(||z_T||_{H_T}^2+||\Xi||_{\X}^2\bigr).
\end{equation}
Moreover, the two solutions satisfy
\begin{equation}\label{eq:duality}
 \E\ip{y(T)}{z_T}-\E\ip{y_0}{z(0)}
 =\E\iint_Q (y\Xi+Fz+\Phi Z){\rm d}x{\rm d}t.
\end{equation}
\end{lemma}
\noindent{\bf Proof.}
By Lemma~\ref{lem:form} and the spectral theorem, there exists an
orthonormal basis $(e_k)_{k\geq1}$ of $H$ such that $-Le_k=\nu_ke_k$,
where $0<\nu_1\leq\nu_2\leq\cdots$ and $\nu_k\to\infty$.
Let $P_n$ be the orthogonal projection from $H$ onto
$V_n={\rm span}\{e_1,\ldots,e_n\}$, namely,
\begin{eqnarray*}
\begin{array}{ll}
 \ds P_nv=\sum_{k=1}^n\ip{v}{e_k}e_k,\quad v\in H.
\end{array}
\end{eqnarray*}

Consider the following finite-dimensional approximation systems
\begin{eqnarray*}
\begin{array}{ll}
 &\ds {\rm d}y^n=(Ly^n+F^n){\rm d}t+\Phi^n{\rm d}W(t),
 \quad y^n(0)=P_ny_0,\\\ns
 &\ds {\rm d}z^n=(-Lz^n+\Xi^n){\rm d}t+Z^n{\rm d}W(t),
 \quad z^n(T)=P_nz_T,
\end{array}
\end{eqnarray*}
where $F^n=P_nF$, $\Phi^n=P_n\Phi$ and $\Xi^n=P_n\Xi$.
By the standard theory of forward and backward stochastic
differential equations, the above systems admit unique
square-integrable adapted solutions.

Applying It\^o's formula to $||y^n||^2$ and $||z^n||^2$, we have
\begin{eqnarray}\label{eq:en-f}
\begin{array}{ll}
 \ds ||y^n(t)||^2+2\int_0^t\en(y^n){\rm d}s
 =||P_ny_0||^2+
 \int_0^t(2\ip{y^n}{F^n}+||\Phi^n||^2){\rm d}s
 +2\int_0^t\ip{y^n}{\Phi^n}{\rm d}W(s)
\end{array}
\end{eqnarray}
and
\begin{eqnarray}\label{eq:en-b}
\begin{array}{ll}
 \ds ||z^n(t)||^2+\int_t^T(2\en(z^n)+||Z^n||^2){\rm d}s
 =||P_nz_T||^2-2\int_t^T\ip{z^n}{\Xi^n}{\rm d}s
 -2\int_t^T\ip{z^n}{Z^n}{\rm d}W(s).
\end{array}
\end{eqnarray}
By \eqref{eq:poincare} and Young's inequality,
\begin{eqnarray*}
\begin{array}{ll}
 \ds 2|\ip{v}{h}|\leq2(2-\alpha)^{-1/2}\en(v)^{1/2}||h||
 \leq\en(v)+(2-\alpha)^{-1}||h||^2.
\end{array}
\end{eqnarray*}
Moreover, for any $u\in\mathcal H$ and $h\in\X$, setting
$M_t=\int_0^t\ip{u}{h}{\rm d}W(s)$, the
Burkholder--Davis--Gundy inequality gives
\begin{eqnarray*}
\begin{array}{ll}
 \ds \E\sup_{t\in[0,T]}|M_t|
 \leq C\E\left(\int_0^T|\ip{u}{h}|^2{\rm d}t\right)^{1/2}
 \leq\varepsilon\E\sup_{t\in[0,T]}||u(t)||^2
 +C_\varepsilon||h||_{\X}^2.
\end{array}
\end{eqnarray*}
In particular, the stochastic integrals have zero expectation.
Taking expectations in \eqref{eq:en-f} at $t=T$ and
\eqref{eq:en-b} at $t=0$, respectively, we get
\begin{eqnarray*}
\begin{array}{ll}
 &\ds \E\int_0^T\en(y^n){\rm d}t
 \leq||y_0||^2+(2-\alpha)^{-1}||F||_{\X}^2+||\Phi||_{\X}^2,\\\ns
 &\ds \E\int_0^T\en(z^n){\rm d}t+||Z^n||_{\X}^2
 \leq||z_T||_{H_T}^2+(2-\alpha)^{-1}||\Xi||_{\X}^2.
\end{array}
\end{eqnarray*}
Noting that $\sup\limits_{t\in[0,T]}|M_T-M_t|
\leq2\sup\limits_{t\in[0,T]}|M_t|$, taking the supremum over $[0,T]$
in \eqref{eq:en-f} and \eqref{eq:en-b} and choosing
$\varepsilon$ sufficiently small, we obtain
\begin{eqnarray*}
\begin{array}{ll}
 &\ds ||y^n||_{\mathcal H}^2
 \leq C\bigl(||y_0||^2+||F||_{\X}^2+||\Phi||_{\X}^2\bigr),\\\ns
 &\ds ||z^n||_{\mathcal H}^2+||Z^n||_{\X}^2
 \leq C\bigl(||z_T||_{H_T}^2+||\Xi||_{\X}^2\bigr),
\end{array}
\end{eqnarray*}
where $C>0$ is independent of $n$.

Put $D_{nm}=P_n-P_m$. Applying the above estimates to the
differences of two approximate solutions gives
\begin{eqnarray*}
\begin{array}{ll}
 &\ds ||y^n-y^m||_{\mathcal H}^2+||z^n-z^m||_{\mathcal H}^2
 +||Z^n-Z^m||_{\X}^2\\\ns
 &\ds\leq C\left(||D_{nm}y_0||^2+||D_{nm}z_T||_{H_T}^2
 +\sum_{h\in\{F,\Phi,\Xi\}}||D_{nm}h||_{\X}^2\right)
 \longrightarrow0
\end{array}
\end{eqnarray*}
as $n,m\to\infty$.
Hence, $(y^n,z^n,Z^n)$ converges strongly to some $(y,z,Z)$
in $\mathcal H\times\mathcal H\times\X$.
Passing to the limit in the corresponding variational formulations
yields \eqref{eq:weak-forward} and \eqref{eq:weak-backward},
as well as \eqref{eq:well-f} and \eqref{eq:well-b}.
Uniqueness follows by testing the equations against each $e_k$.
Furthermore, by uniqueness of the finite-dimensional solutions,
\begin{equation}\label{eq:spectral-limit}
 (y^n,z^n,Z^n)=(P_ny,P_nz,P_nZ)\longrightarrow(y,z,Z)
 \quad\text{in }\mathcal H\times\mathcal H\times\X.
\end{equation}

It remains to prove \eqref{eq:duality}.
By the self-adjointness of $L$ and It\^o's product formula,
\begin{eqnarray*}
\begin{array}{ll}
 \ds {\rm d}\ip{y^n}{z^n}
 =\bigl(\ip{F^n}{z^n}+\ip{y^n}{\Xi^n}+\ip{\Phi^n}{Z^n}\bigr){\rm d}t
 +\bigl(\ip{\Phi^n}{z^n}+\ip{y^n}{Z^n}\bigr){\rm d}W(t).
\end{array}
\end{eqnarray*}
Integrating over $(0,T)$ and taking expectations, we can see that
\begin{eqnarray*}
\begin{array}{ll}
 \ds \E\ip{y^n(T)}{P_nz_T}-\E\ip{P_ny_0}{z^n(0)}
 =\E\iint_Q(y^n\Xi^n+F^nz^n+\Phi^nZ^n){\rm d}x{\rm d}t.
\end{array}
\end{eqnarray*}
Letting $n\to\infty$ and using \eqref{eq:spectral-limit}
give \eqref{eq:duality}. This completes the proof.
\hfill$\Box$

\ms

The following result establishes the well-posedness of the semilinear
systems \eqref{1a} and \eqref{1b} for given admissible controls.

\begin{proposition}\label{prop:semilinear-wp}
Let assumptions ${\bf (H_1)}$ and ${\bf (H_2)}$ be satisfied.
Then, for any $y_0\in H$ and $(u_1,u_2)\in\X_0\times\X$,
 \eqref{1a} admits a unique solution $y\in\mathcal H$.

Under assumption ${\bf (H_3)}$, for any
$z_T\in H_T$ and $v_1\in\X_0$,  \eqref{1b} admits a unique
solution $(z,Z)\in\mathcal H\times\X$.
\end{proposition}

\noindent{\bf Proof.}
For any $\beta\in\mathbb R$, set
\begin{eqnarray*}
\begin{array}{ll}
 &\ds ||v||_\beta^2=\E\int_0^T e^{\beta t}||v(t)||^2{\rm d}t.
\end{array}
\end{eqnarray*}
By ${\bf (H_1)}$--${\bf (H_3)}$, for any $(v,q)\in\X^2$,
we have
\begin{eqnarray*}
\begin{array}{ll}
 &\ds ||f(v)||_{\X}^2\leq L_f^2||v||_{\X}^2,\qquad ||g(v)||_{\X}^2\leq2||g(0)||_{\X}^2+2L_g^2||v||_{\X}^2,\\\ns
 &\ds ||\tF(v,q)||_{\X}^2
 \leq2L_b^2(||v||_{\X}^2+||q||_{\X}^2).
\end{array}
\end{eqnarray*}
By Lemma~\ref{lem:linear}, define $\Gamma_+:\X\to\X$ by
$\Gamma_+(v)=y$, where $y$ solves \eqref{eq:linear-forward-prelim}
with $F=f(v)+\chi_{G_0}u_1$ and $\Phi=g(v)+u_2$.
Similarly, define $\Gamma_-:\X^2\to\X^2$ by
$\Gamma_-(v,q)=(z,Z)$, where $(z,Z)$ solves
\eqref{eq:linear-backward-prelim} with
$\Xi=\tF(v,q)+\chi_{G_0}v_1$.

Denote by $\delta$ the difference of any two corresponding quantities.
For $k\geq2$, applying It\^o's formula to $e^{-kt}||\delta y^n||^2$,
taking expectations and passing to the limit as $n\to\infty$, we have
\begin{eqnarray*}
\begin{array}{ll}
 \ds e^{-kT}\E||\delta y(T)||^2+k||\delta y||_{-k}^2
 +2\E\int_0^T e^{-kt}\en(\delta y){\rm d}t
 &\ds=2\E\int_0^T e^{-kt}\ip{\delta y}{\delta f}{\rm d}t
 +||\delta g||_{-k}^2\\\ns
 &\ds\leq \frac{k}{2}||\delta y||_{-k}^2+
 \frac{2}{k}||\delta f||_{-k}^2+||\delta g||_{-k}^2\\\ns
 &\ds\leq \frac{k}{2}||\delta y||_{-k}^2+
 \left(\frac{2L_f^2}{k}+L_g^2\right)||\delta v||_{-k}^2.
\end{array}
\end{eqnarray*}
Similarly, applying It\^o's formula to $e^{kt}||\delta z^n||^2$,
we obtain
\begin{eqnarray*}
\begin{array}{ll}
 &\ds \E||\delta z(0)||^2+k||\delta z||_k^2+||\delta Z||_k^2+
 2\E\int_0^T e^{kt}\en(\delta z){\rm d}t\\\ns
 &\ds=-2\E\int_0^T e^{kt}\ip{\delta z}{\delta\tF}{\rm d}t
 \leq\frac{k}{2}||\delta z||_k^2+ \frac{2}{k}||\delta\tF||_k^2
 \leq\frac{k}{2}||\delta z||_k^2+ \frac{4L_b^2}{k}(||\delta v||_k^2+||\delta q||_k^2).
\end{array}
\end{eqnarray*}
Consequently,
\begin{eqnarray*}
\begin{array}{ll}
 \ds ||\delta y||_{-k}^2
 \leq\left(\frac{4L_f^2}{k^2}+\frac{2L_g^2}{k}\right)
 ||\delta v||_{-k}^2,\qquad
 ||\delta z||_k^2+||\delta Z||_k^2
 \leq\frac{4L_b^2}{k}(||\delta v||_k^2+||\delta q||_k^2).
\end{array}
\end{eqnarray*}
Choosing $k$ sufficiently large such that
\begin{eqnarray*}
\begin{array}{ll}
 &\ds \max\left\{\frac{4L_f^2}{k^2}+\frac{2L_g^2}{k},
 \frac{4L_b^2}{k}\right\}<1,
\end{array}
\end{eqnarray*}
we conclude that $\Gamma_+$ and $\Gamma_-$ are contractions
in the corresponding weighted spaces. The desired result follows
from the Banach fixed point theorem and Lemma~\ref{lem:linear}.
\hfill$\Box$

\section{Carleman estimate}\label{sec:carleman}

The aim of this section is to establish a global Carleman estimate
for \eqref{eq:linear-backward-prelim} with an additional estimate
for the initial value $z(0)$.

\subsection{The weight functions}

We construct the spatial weight separately near the two endpoints.
For $\sigma\in\mathbb R$, let
\begin{eqnarray*}
\begin{array}{ll}
 &\ds h(\sigma)=\begin{cases}e^{-1/\sigma},&\sigma>0,\\0,&\sigma\leq0.\end{cases}
\end{array}
\end{eqnarray*}
Define $\zeta(\sigma)=h(\sigma)/(h(\sigma)+h(1-\sigma))$.
On $(0,1)$, we have
\begin{eqnarray*}
\begin{array}{ll}
 &\ds \zeta'(\sigma)=
 \frac{h'(\sigma)h(1-\sigma)+h(\sigma)h'(1-\sigma)}
 {(h(\sigma)+h(1-\sigma))^2}\geq0 .
\end{array}
\end{eqnarray*}
Consequently, the cut-off function
\begin{eqnarray*}
\begin{array}{ll}
 &\ds \xi(x)=1-\zeta\left(\frac{x-x_1}{x_2-x_1}\right)
\end{array}
\end{eqnarray*}
equals $1$ on $[0,x_1]$ and $0$ on $[x_2,1]$.
Fix $x_*\in G_1$ and put $D(x)=(1-x_*)x+x_*(1-x)$.
The function $\phi(x)=(1-x_*)x/D(x)$ satisfies
\begin{eqnarray*}
\begin{array}{ll}
 &\ds \phi_x=\frac{x_*(1-x_*)}{D(x)^2}>0.
\end{array}
\end{eqnarray*}
Hence, for
$d(x)=\phi(x)(1-\phi(x))$, we have
\begin{eqnarray*}
\begin{array}{ll}
 &\ds d_x=(1-2\phi)\phi_x .
\end{array}
\end{eqnarray*}
Thus, $d>0$ in $G$, $d(0)=d(1)=0$, $d_x(1)<0$ and
$\min\limits_{[0,1]\setminus G_1}|d_x|>0$.

For $\mu\geq1$ and $c_\varphi>0$, set
\begin{eqnarray*}
\begin{array}{ll}
 \ds c_0=(2-\alpha)^{-2}+c_\varphi,\qquad c_1=e^{\mu||d||_{L^\infty}}+c_\varphi .
\end{array}
\end{eqnarray*}
Let
\begin{eqnarray*}
\begin{array}{ll}
 \ds \varphi_1(x)=\frac{x^{2-\alpha}}{(2-\alpha)^2}-c_0,\qquad \varphi_2(x)=e^{\mu d(x)}-c_1,
\end{array}
\end{eqnarray*}
and define the spatial weight function $\varphi$ by
\begin{equation*}
 \varphi(x)=\xi(x)\varphi_1(x)+(1-\xi(x))\varphi_2(x).
\end{equation*}
Clearly, $\varphi(x)\leq-c_\varphi<0$ for all $x\in[0,1]$.
For convenience, introduce the following notation
\begin{eqnarray}\label{eq:spatial-coeff}
\begin{array}{ll}
 \eta=a\varphi_x^2,\qquad D_\varphi=2a\varphi_{xx}+a_x\varphi_x,
 \qquad J_\varphi=\bigl(a(a\varphi_x)_{xx}\bigr)_x.
\end{array}
\end{eqnarray}
Then,
\begin{eqnarray*}
\begin{array}{ll}
 &\ds \eta_x=a_x\varphi_x^2+2a\varphi_x\varphi_{xx}=\varphi_xD_\varphi .
\end{array}
\end{eqnarray*}

The following lemma gives some properties of the weight function
$\varphi$ which will be used in the proof of the Carleman estimate.

\begin{lemma}\label{lem:profile}
There exists a constant $\mu_0\geq1$ such that for any fixed
$\mu\geq\mu_0$, $\varphi_x(1)<0$ and there exist two positive
constants $c$ and $C$ such that
\begin{eqnarray}\label{eq:b-properties}
\begin{array}{ll}
 0\leq\eta+|J_\varphi|\leq Cx^{2-\alpha},\qquad
 |(a\varphi_x)_x|\leq C
\end{array}
\end{eqnarray}
and
\begin{eqnarray}\label{eq:positive-profile}
\begin{array}{ll}
 D_\varphi\geq c-C\chi_{G_1},\qquad
 \eta D_\varphi\geq cx^{2-\alpha}-C\chi_{G_1}
\end{array}
\end{eqnarray}
for all $x\in G$.
\end{lemma}

\noindent{\bf Proof.}
For $x\in(0,x_1]$, $\varphi=\varphi_1$. A direct calculation yields
\begin{eqnarray*}
\begin{array}{ll}
 \ds \varphi_x=\frac{x^{1-\alpha}}{2-\alpha},\qquad
 \varphi_{xx}=\frac{1-\alpha}{2-\alpha}x^{-\alpha},\qquad
 a\varphi_x=\frac{x}{2-\alpha}.
\end{array}
\end{eqnarray*}
Consequently,
\begin{eqnarray*}
\begin{array}{ll}
 \ds J_\varphi=0,\qquad
 D_\varphi=\frac{2(1-\alpha)+\alpha}{2-\alpha}=1,\qquad
 \eta D_\varphi=\eta=\frac{x^{2-\alpha}}{(2-\alpha)^2}.
\end{array}
\end{eqnarray*}

For $x\in[x_2,1]$, $\varphi=\varphi_2$ and
\begin{eqnarray*}
\begin{array}{ll}
 \ds \varphi_x=\mu e^{\mu d}d_x,\qquad
 \varphi_{xx}=\mu e^{\mu d}(d_{xx}+\mu d_x^2).
\end{array}
\end{eqnarray*}
In particular, $\varphi_x(1)=\mu d_x(1)<0$.
Since $\min_{x\in[x_2,1]}ad_x^2>0$, for sufficiently large $\mu$,
\begin{eqnarray*}
\begin{array}{ll}
 &\ds D_\varphi=\mu e^{\mu d}(2\mu ad_x^2+2ad_{xx}+a_xd_x)
 \geq\mu^2ae^{\mu d}d_x^2\geq c,\\\ns
 &\ds \eta D_\varphi=\mu^2ae^{2\mu d}d_x^2D_\varphi
 \geq\mu^4a^2e^{3\mu d}d_x^4\geq c.
\end{array}
\end{eqnarray*}
Combining the above estimates with the smoothness of $a$ and
$\varphi$ on $[x_1,1]$ gives
\eqref{eq:b-properties} and \eqref{eq:positive-profile}.
\hfill$\Box$

\ms

We introduce a time-dependent weight function $\gamma$ which is
constant near $t=0$ and singular only at $t=T$. Let $\delta_0=\min\{T/8,1/4\}$, $t_0=T-\delta_0$ and
$t_1=T-\delta_0/2$. Define the time-dependent function
$\gamma$ by
\begin{eqnarray*}
\begin{array}{ll}
 \ds\gamma(t)=\left\{
 \begin{array}{ll}
 1, & t\in[0,t_0],\\\ns
 \ds 1+\zeta\left(\frac{t-t_0}{t_1-t_0}\right)
 \left(\frac{1}{(T-t)^4}-1\right),
 & t\in(t_0,t_1),\\\ns
 \ds\frac{1}{(T-t)^4}, & t\in[t_1,T).
 \end{array}
 \right.
\end{array}
\end{eqnarray*}
Clearly, $\gamma\in C^\infty([0,T))$, $\gamma\geq1$ and
\begin{eqnarray}\label{eq:gamma-derivatives}
\begin{array}{ll}
 0\leq\gamma'(t)\leq C_T\gamma^{5/4}(t),\qquad
 |\gamma''(t)|\leq C_T\gamma^{3/2}(t).
\end{array}
\end{eqnarray}
Fix $\kappa>1+||\eta||_{L^\infty(G)}$, for any $\lambda\geq1$,
set $\rho(t)=\lambda\gamma(t)$ and introduce the following
weight functions
\begin{eqnarray}\label{eq:carleman-weights}
\begin{array}{ll}
 \ell(x,t)=\rho(t)\varphi(x)-\kappa\lambda^2(T-t),\qquad
 \theta(x,t)=e^{\ell(x,t)}.
\end{array}
\end{eqnarray}
Throughout the sequel, $c$ and $C$ denote generic positive
constants which may vary from line to line and are independent
of $\lambda$, unless otherwise stated.

\subsection{A weighted identity}

For fixed $n\in\mathbb N$, set $\Xi^n=P_n\Xi$ and let
$(z^n,Z^n)$ solve \eqref{eq:linear-backward-prelim} with data
$(P_nz_T,\Xi^n)$. In this subsection we suppress the superscript
$n$ on $z^n$, $Z^n$ and $\Xi^n$.

Let $v=\theta z$ and set
\begin{eqnarray*}
\begin{array}{ll}
 A=-\ell_t+a\ell_x^2,\qquad
 I=Lv+Av.
\end{array}
\end{eqnarray*}
Furthermore, we also introduce the following notations
\begin{eqnarray}\label{eq:BK}
\begin{array}{ll}
 B=a^2\ell_{xx}+a(a\ell_x)_x,\qquad
 K=-\frac12 A_t+a\ell_xA_x-\frac12(a(a\ell_x)_{xx})_x,
\end{array}
\end{eqnarray}
and
\begin{equation*}
 \mathcal J=-\ell_x|av_x|^2-a\ell_xAv^2-(a\ell_x)_x vav_x
            +\frac12a(a\ell_x)_{xx}v^2.
\end{equation*}
Here and henceforth, $({\rm d}v)^2$ denotes the differential of
the quadratic variation of $v$ for each fixed $x\in G$.
Since $(a(e_k)_x)_x=-\nu_ke_k$ and $a\geq\delta^\alpha$
on $[\delta,1]$ for any $\delta\in(0,1)$, it follows that
$e_k\in C^\infty([\delta,1])$. Thus, spatial differentiation
can be performed term by term in the finite-dimensional
approximations.

\begin{lemma}\label{lem:identity}
Let $(z,Z)$ be the finite-dimensional solution specified above.
Then, for $0<x<1$ and $0\leq t<T$, the following identity holds
in the sense of stochastic differentials, almost surely,
\begin{eqnarray}\label{eq:carleman-identity}
\begin{array}{ll}
 \ds \theta I({\rm d}z+Lz{\rm d}t)
 &\ds=\bigl(I^2+Bv_x^2+Kv^2+\partial_x\mathcal J\bigr){\rm d}t
      +(av_x{\rm d}v)_x\\\ns
 &\ds \quad +\frac 1 2{\rm d}(Av^2-av_x^2)
       +\frac 1 2a({\rm d}v_x)^2-\frac 1 2 A({\rm d}v)^2 .
\end{array}
\end{eqnarray}
\end{lemma}

\noindent{\bf Proof.}
The change $z=e^{-\ell}v$ gives
\begin{eqnarray*}
\begin{array}{ll}
 &\ds \theta{\rm d}z={\rm d}v-\ell_t v{\rm d}t,\qquad
 \theta az_x=av_x-a\ell_xv,\\\ns
 &\ds \theta Lz=(av_x-a\ell_xv)_x-\ell_x(av_x-a\ell_xv)
       =Lv-2a\ell_xv_x+(a\ell_x^2-(a\ell_x)_x )v .
\end{array}
\end{eqnarray*}
Consequently, the equation for $v$ is
\begin{eqnarray*}
\begin{array}{ll}
 &\ds {\rm d}v+\bigl[Lv-2a\ell_xv_x+(A-(a\ell_x)_x)v\bigr]{\rm d}t
 =\theta\Xi{\rm d}t+\theta Z{\rm d}W(t).
\end{array}
\end{eqnarray*}
Since $\theta(\cdot,t)\to0$ uniformly as $t\to T$,
$v(\cdot,T)=0$ in $H$. Multiplying the transformed
differential by $I$, we obtain
\begin{equation}\label{eq:conjugated}
 \theta I({\rm d}z+Lz{\rm d}t)=I{\rm d}v+I^2{\rm d}t-(2a\ell_xv_x+(a\ell_x)_x v)(Lv+Av){\rm d}t .
\end{equation}
The time differentials are
\begin{eqnarray*}
\begin{array}{ll}
 &\ds Av{\rm d}v
 =\frac 1 2{\rm d}(Av^2)-\frac 1 2 A_t v^2{\rm d}t-\frac 1 2 A({\rm d}v)^2,\\\ns
 &\ds Lv{\rm d}v
 =(av_x{\rm d}v)_x-av_x{\rm d}v_x
  =(av_x{\rm d}v)_x-\frac 1 2{\rm d}(av_x^2)+\frac 1 2 a({\rm d}v_x)^2.
\end{array}
\end{eqnarray*}
For the four remaining products,
\begin{eqnarray*}
\begin{array}{ll}
 &\ds -2a\ell_xv_xLv
 =-\ell_x\bigl((av_x)^2\bigr)_x
  =-\bigl(\ell_x(av_x)^2\bigr)_x+a^2\ell_{xx}v_x^2,\\\ns
 &\ds -(a\ell_x)_x vLv
 =-((a\ell_x)_x vav_x)_x+a(a\ell_x)_x v_x^2+a(a\ell_x)_{xx}vv_x\\\ns
 &\ds \qquad\qquad\quad~~=-((a\ell_x)_x vav_x)_x+a(a\ell_x)_x v_x^2
 +\frac12(a(a\ell_x)_{xx}v^2)_x-\frac12(a(a\ell_x)_{xx})_xv^2,\\\ns
 &\ds -2a\ell_xv_xAv=-(a\ell_xAv^2)_x+(a\ell_xA)_xv^2,\\\ns
 &\ds -(a\ell_x)_x vAv=-(a\ell_x)_x Av^2 .
\end{array}
\end{eqnarray*}
Since $(a\ell_xA)_x-(a\ell_x)_x A=a\ell_xA_x$, substitution in \eqref{eq:conjugated}
gives \eqref{eq:carleman-identity}.
\hfill$\Box$

\ms

We next derive a lower bound for the integral of $Bv_x^2+Kv^2$
over $G$ by making use of the interpolation inequality
\eqref{eq:parameter-interpolation}.

\begin{lemma}\label{lem:bulk}
There exist $c,C>0$ and $\lambda_0\geq1$ such that, for
$\lambda\geq\lambda_0$, $t<T$ and $v\in {H^1_\alpha(0,1)}$,
\begin{eqnarray}\label{eq:bulk}
\begin{array}{ll}
 \ds \int_G (Bv_x^2+Kv^2){\rm d}x
\geq c\int_G\bigl(\rho a v_x^2+\rho^2(1+\rho x^{2-\alpha})v^2\bigr){\rm d}x
 -C\int_{G_1}(\rho a v_x^2+\rho^3v^2){\rm d}x .
\end{array}
\end{eqnarray}
\end{lemma}

\noindent{\bf Proof.}
By \eqref{eq:spatial-coeff} and \eqref{eq:carleman-weights},
\begin{eqnarray*}
\begin{array}{ll}
 &\ds B=\rho (a^2 \varphi_{xx}+a(a\varphi_x)_x)=\rho aD_\varphi,\qquad
 A=-\rho'\varphi-\kappa\lambda^2+\rho^2\eta,\\\ns
 &\ds A_t=-\rho''\varphi+2\rho \rho'\eta,\qquad
 A_x=-\rho'\varphi_x+\rho^2\varphi_xD_\varphi.
\end{array}
\end{eqnarray*}
Thus,
\begin{eqnarray*}
\begin{array}{ll}
 &\ds a\ell_xA_x=\rho a\varphi_x(-\rho'\varphi_x+\rho^2\varphi_xD_\varphi)
          =-\rho \rho'\eta+\rho^3\eta D_\varphi .
\end{array}
\end{eqnarray*}
Using $(a(a\ell_x)_{xx})_x=\rho J_\varphi$ in \eqref{eq:BK}, we have
\begin{eqnarray*}
\begin{array}{ll}
\ds K=-\frac12(-\rho''\varphi+2\rho \rho'\eta)-\rho \rho'\eta+\rho^3\eta D_\varphi-\frac12\rho J_\varphi
=\rho^3\eta D_\varphi-2\rho \rho'\eta+\frac12\rho''\varphi-\frac12\rho J_\varphi.
\end{array}
\end{eqnarray*}
The constant $-\kappa\lambda^2$ disappears from $A_t$ and $A_x$.
Since $\rho(0)=\lambda$ and $\rho'(0)=0$, we know that
\begin{equation}\label{eq:A0}
 A(x,0)=\lambda^2(\eta(x)-\kappa)\leq-\lambda^2 .
\end{equation}
For the time derivatives, \eqref{eq:gamma-derivatives} yields
\begin{eqnarray*}
\begin{array}{ll}
 \ds \frac{|\rho'|}{\rho^2}=\frac{|\gamma'|}{\lambda\gamma^2}
 \leq\frac{C}{\lambda\gamma^{3/4}},\qquad
 \frac{|\rho''|}{\rho^2}=\frac{|\gamma''|}{\lambda\gamma^2}
 \leq\frac{C}{\lambda\sqrt\gamma}.
\end{array}
\end{eqnarray*}
Let $\mathcal D_\rho(v)=\rho\en(v)+\rho^3\int_G x^{2-\alpha}v^2{\rm d}x$.
Since $\rho\geq\lambda$, \eqref{eq:b-properties} and
\eqref{eq:parameter-interpolation} imply
\begin{eqnarray*}
\begin{array}{ll}
 &\ds \int_G(2\rho|\rho'|\eta+\frac12 \rho|J_\varphi|)v^2{\rm d}x
 \leq C\left(\frac1{\lambda\gamma^{3/4}}+
               \frac1{\lambda^2}\right)\rho^3\int_G x^{2-\alpha}v^2{\rm d}x,\\\ns
 &\ds \frac 1 2 |\rho''|\int_G |\varphi|v^2{\rm d}x
 \leq\frac{C}{\lambda\sqrt\gamma}\rho^2||v||^2
 \leq\frac{C}{\lambda\sqrt\gamma}\mathcal D_\rho(v).
\end{array}
\end{eqnarray*}
The principal part is bounded from below by \eqref{eq:positive-profile},
\begin{eqnarray*}
\begin{array}{ll}
 \ds\int_G(\rho aD_\varphi v_x^2+\rho^3\eta D_\varphi v^2){\rm d}x
 \geq c_*\mathcal D_\rho(v)
 -C\int_{G_1}(\rho a v_x^2+\rho^3v^2){\rm d}x .
\end{array}
\end{eqnarray*}
Subtracting the two error bounds gives
\begin{eqnarray*}
\begin{array}{ll}
 &\ds \int_G(Bv_x^2+Kv^2){\rm d}x
 \geq\left(c_*-\frac C\lambda\right)\mathcal D_\rho(v)
   -C\int_{G_1}(\rho a v_x^2+\rho^3v^2){\rm d}x .
\end{array}
\end{eqnarray*}
Choosing $\lambda_0\geq1$ sufficiently large such that
$C/\lambda_0\leq c_*/2$ and noting that
$2\mathcal D_\rho(v)\geq\mathcal D_\rho(v)+\rho^2||v||^2$,
we obtain \eqref{eq:bulk} for all $\lambda\geq\lambda_0$.
This completes the proof.
\hfill$\Box$

\subsection{A global Carleman estimate for the backward equation}

In this subsection, we establish a global Carleman estimate for
the backward stochastic degenerate parabolic equation
\eqref{eq:linear-backward-prelim} by means of the weighted identity
obtained in Lemma~\ref{lem:identity}. In particular, the weight
function introduced above allows us to obtain an additional
estimate for the initial value $z(0)$, which plays a crucial role
in the proof of the null controllability of the forward system.

\begin{proposition}\label{prop:carleman}
There exist two positive constants $\lambda_0$ and $C$, depending
only on $\alpha$, $T$, $G_1$, $G_2$,
$x_*$, $c_\varphi$, $\mu$ and $\kappa$, such that for any $\lambda\geq\lambda_0$,
$z_T\in L^2_{\mathcal F_T}(\Omega;L^2(G))$ and
$\Xi\in\LL(0,T;L^2(G))$, the corresponding solution
$(z,Z)\in\mathcal H\times\X$ of \eqref{eq:linear-backward-prelim}
satisfies the following Carleman estimate
\begin{eqnarray}\label{eq:carleman}
\begin{array}{ll}
 &\ds \lambda^2\E\int_G\theta^2(x,0)|z(x,0)|^2{\rm d}x
 +\E\iint_Q \rho\theta^2x^\alpha|z_x|^2{\rm d}x{\rm d}t
 +\E\iint_Q \rho^2\theta^2
 (1+\rho x^{2-\alpha})|z|^2{\rm d}x{\rm d}t\\\ns
 &\ds\leq C\E\iint_{Q_2}\rho^3\theta^2|z|^2{\rm d}x{\rm d}t
 +C\E\iint_Q\theta^2|\Xi|^2{\rm d}x{\rm d}t
 +C\E\iint_Q \rho^2\theta^2|Z|^2{\rm d}x{\rm d}t.
\end{array}
\end{eqnarray}
\end{proposition}

\noindent{\bf Proof.}
Fix $n\in\mathbb N$ and $0<\tau<T$. We integrate
\eqref{eq:carleman-identity} over $G\times(0,T-\tau)$
for the projected solution and let $\tau\to 0$ before
passing to the limit as $n\to\infty$. Until the last step,
we write $(z,Z,\Xi)$ for $(z^n,Z^n,\Xi^n)$, where $\Xi^n=P_n\Xi$.

\smallskip
\noindent{\bf Step 1.} \textit{Spatial boundary terms.}

For each eigenfunction $e_k$, we have
\begin{eqnarray*}
\begin{array}{ll}
 \ds \int_G a|(\theta e_k)_x|^2{\rm d}x
 \leq 2\int_G\theta^2 \bigl(a|(e_k)_x|^2+\rho^2\eta e_k^2\bigr){\rm d}x
\leq 2||\theta||_{L^\infty(G)}^2
     \bigl(\nu_k+\rho^2||\eta||_{L^\infty(G)}\bigr).
\end{array}
\end{eqnarray*}
Together with the corresponding Dirichlet boundary conditions,
this implies that $\theta e_k\in H^1_\alpha(0,1)$.
Moreover,
\begin{eqnarray*}
\begin{array}{ll}
 &\ds L(\theta e_k)
 =\theta\bigl(-\nu_ke_k+2a\ell_x(e_k)_x
                   +((a\ell_x)_x+\rho^2\eta)e_k\bigr).
\end{array}
\end{eqnarray*}
For the term involving $(e_k)_x$, we have
\begin{eqnarray*}
\begin{array}{ll}
 &\ds ||a\ell_x(e_k)_x||^2
 =\rho^2\int_G \eta a|(e_k)_x|^2{\rm d}x
 \leq \rho^2||\eta||_{L^\infty(G)}\nu_k.
\end{array}
\end{eqnarray*}
By Lemma~\ref{lem:profile},
$||(a\ell_x)_x||_{L^\infty(G)}=\rho||(a\varphi_x)_x||_{L^\infty(G)}
\leq C\rho$. Hence,
\begin{eqnarray*}
\begin{array}{ll}
 &\ds ||L(\theta e_k)||\leq C e^{-c_\varphi \rho}
 (\nu_k+\rho\sqrt{\nu_k}+\rho^2)<\infty .
\end{array}
\end{eqnarray*}
Since $a(\theta e_k)_x\in H$ and its distributional derivative
belongs to $H$, we have $a(\theta e_k)_x\in H^1(G)$.
Hence, by Lemma~\ref{lem:form},
$v=\theta z\in D(L)$.

To deal with the boundary term $(av_x{\rm d}v)_x$, we write
\begin{eqnarray*}
\begin{array}{ll}
 &\ds {\rm d}v=U{\rm d}t+P{\rm d}W(t),
\end{array}
\end{eqnarray*}
where
\begin{eqnarray*}
\begin{array}{ll}
 \ds U=\theta(-Lz+\Xi+\ell_tz),\qquad P=\theta Z.
\end{array}
\end{eqnarray*}
The two multipliers in this formula satisfy
\begin{eqnarray*}
\begin{array}{ll}
 &\ds \sqrt a \theta_x=\theta\sqrt a \ell_x,\quad
 \sqrt a (\theta\ell_t)_x
 =\theta\sqrt a\bigl(\ell_x\ell_t+(\ell_t)_x\bigr),\quad
 \sqrt a|\ell_x|=\rho\sqrt\eta,\quad
 \sqrt a|(\ell_t)_x|=|\rho'|\sqrt\eta.
\end{array}
\end{eqnarray*}
For $\beta=\theta$ or $\theta\ell_t$ and $u\in V$, we get
\begin{eqnarray*}
\begin{array}{ll}
 &\ds \en(\beta u)\leq 2||\beta||_{L^\infty(G)}^2\en(u)
       +2||\sqrt a\beta_x||_{L^\infty(G)}^2||u||^2.
\end{array}
\end{eqnarray*}
Both multipliers preserve the Dirichlet traces, so $\beta u\in V$.
Since $z,Lz,\Xi,Z\in{\rm span}\{e_1,\ldots,e_n\}$,
we obtain $U,P\in H^1_\alpha(0,1)$ a.e.

By Lemma~\ref{lem:form}, for $h=U,P$,
\begin{eqnarray*}
\begin{array}{ll}
 &\ds \int_G(av_xh)_x{\rm d}x
 =\int_G(Lv)h{\rm d}x+\int_G av_xh_x{\rm d}x=0.
\end{array}
\end{eqnarray*}
Write $z_k=(z,e_k)$, $Z_j=(Z,e_j)$ and $b_k=\theta e_k$.
For fixed $n$, the spatial integral of the coefficient
of $\mathrm{d}W(t)$ is the finite sum
\begin{eqnarray*}
\begin{array}{ll}
 \ds\int_G(av_xP)_x{\rm d}x
 =\sum_{k,j=1}^nz_k Z_j
 \bigl((Lb_k,b_j)+\varrho(b_k,b_j)\bigr)=0.
\end{array}
\end{eqnarray*}
Since all the deterministic coefficients are bounded on
$[0,T-\tau]$, and
\begin{eqnarray*}
\begin{array}{ll}
 \ds\mathbb E\left(\int_0^{T-\tau}|z_kZ_j|^2{\rm d}t\right)^{1/2}
 &\ds\leq\mathbb E\left[
 \sup_{0\leq t\leq T}|z_k(t)|
 \left(\int_0^T|Z_j|^2{\rm d}t\right)^{1/2}\right]\\\ns
 &\ds\leq\left(\mathbb E\sup_{0\leq t\leq T}|z_k(t)|^2\right)^{1/2}
 \left(\mathbb E\int_0^T|Z_j|^2{\rm d}t\right)^{1/2}
 <\infty,
\end{array}
\end{eqnarray*}
the stochastic integrals in the finite-dimensional expansion
are well defined and have zero expectation.
Consequently,
\begin{eqnarray*}
\begin{array}{ll}
 \ds\int_G(av_x{\rm d}v)_x{\rm d}x
 =\left(\int_G(av_xU)_x{\rm d}x\right){\rm d}t
+\left(\int_G(av_xP)_x{\rm d}x\right){\rm d}W(t)=0.
\end{array}
\end{eqnarray*}

It remains to evaluate $\mathcal J$. For $0<x<x_1$ we have
$\ell_x=\rho x^{1-\alpha}/(2-\alpha)$. Thus, $(a\ell_x)_x=\rho/(2-\alpha)$
and $(a\ell_x)_{xx}=0$. Since $|A|\leq C\rho^2$,
\begin{eqnarray*}
\begin{array}{ll}
 &\ds |\mathcal J(x,t)|\leq
 \frac{\rho x^{1-\alpha}}{2-\alpha}|av_x|^2
 +C\rho^3x|v|^2+\frac{\rho}{2-\alpha}|v||av_x|.
\end{array}
\end{eqnarray*}
If $\alpha<1$, use $v(0,t)=0$ to obtain
\begin{eqnarray*}
\begin{array}{ll}
 &\ds |v(x,t)|^2=\left|\int_0^x v_x(\zeta,t){\rm d}\zeta\right|^2
 \leq\frac{x^{1-\alpha}}{1-\alpha}\en(v).
\end{array}
\end{eqnarray*}
As $av_x\in H^1(G)$, $M_v=||av_x||_{L^\infty(G)}$ is finite. Hence,
\begin{eqnarray*}
\begin{array}{ll}
 &\ds |\mathcal J(x,t)|\leq C\bigl(\rho x^{1-\alpha}M_v^2+
 \rho^3x^{2-\alpha}\en(v)
 +\rho x^{(1-\alpha)/2}\en(v)^{1/2}M_v\bigr)\longrightarrow0 .
\end{array}
\end{eqnarray*}
If $\alpha\geq1$, Lemma~\ref{lem:form} gives $(av_x)(0,t)=0$.
It follows that
\begin{eqnarray*}
\begin{array}{ll}
 &\ds |av_x(x,t)|=\left|\int_0^x Lv(\zeta,t){\rm d}\zeta\right|
       \leq\sqrt x||Lv||.
\end{array}
\end{eqnarray*}
By \eqref{eq:left-limit}, we obtain
\begin{eqnarray*}
\begin{array}{ll}
 &\ds |\mathcal J(x,t)|\leq C\bigl(\rho x^{2-\alpha}||Lv||^2
 +\rho^3 x|v|^2+\rho\sqrt{x}|v|\cdot||Lv||\bigr)\longrightarrow0.
\end{array}
\end{eqnarray*}
In both cases $\mathcal J(0,t)=0$. At $x=1$,
$v(1,t)=0$, 
\begin{equation}\label{eq:space-flux}
 \int_G\partial_x\mathcal J{\rm d}x
 =\mathcal J(1,t)-\mathcal J(0,t)
 =-\rho \varphi_x(1)|(av_x)(1,t)|^2\geq0 .
\end{equation}
Here the integral is first evaluated on $(\delta,1)$ and then
$\delta\downarrow0$. The other spatial products in
\eqref{eq:conjugated} are integrable since $Lv\in H$ and
$(a\ell_x)^2/a=\rho^2\eta$ is bounded in space at each fixed $t<T$.

\smallskip
\noindent{\bf Step 2.} \textit{Time traces and stochastic terms.}
For $v=\theta z$, using $v_x=\theta(z_x+\ell_x z)$ yields
\begin{eqnarray*}
\begin{array}{ll}
 &\ds \int_G(|A|v^2+a v_x^2){\rm d}x
 \leq C e^{-2c_\varphi \rho}\bigl(\rho^2||z||^2+\en(z)\bigr)
 \leq C e^{-2c_\varphi \rho}(\rho^2+\nu_n)||z||^2 .
\end{array}
\end{eqnarray*}
The expectation of this bound at $T-\tau$ is at most
\begin{eqnarray*}
\begin{array}{ll}
 &\ds C e^{-2c_\varphi \rho(T-\tau)}
  \bigl([\rho(T-\tau)]^2+\nu_n\bigr)\E\sup_t||z(t)||^2
 \longrightarrow0\quad(\tau\downarrow0).
\end{array}
\end{eqnarray*}
At $t=0$, by \eqref{eq:A0}
\begin{equation}\label{eq:initial-term}
 \ds\frac12\E\int_G(av_x^2-Av^2)(x,0){\rm d}x
 \geq \frac12\lambda^2\E||\theta(\cdot,0)z(0)||^2 .
\end{equation}
The two quadratic variations are
\begin{eqnarray*}
\begin{array}{ll}
 \ds ({\rm d}v)^2=\theta^2 Z^2{\rm d}t,\qquad
 ({\rm d}v_x)^2=\theta^2|Z_x+\ell_x Z|^2{\rm d}t .
\end{array}
\end{eqnarray*}
At fixed rank,
\begin{eqnarray*}
\begin{array}{ll}
 &\ds \theta I=\theta^2\bigl(Lz+2a\ell_xz_x+((a\ell_x)_x +\rho^2\eta+A)z\bigr),\\\ns
 &\ds ||\theta I||\leq C e^{-2c_\varphi \rho}(\nu_n+\rho\sqrt{\nu_n}+\rho^2)||z||
              \leq C_n||z||,\\\ns
 &\ds \E\left(\int_0^T|\ip{\theta I}{Z}|^2{\rm d}t\right)^{1/2}
 \leq C_n\left(\E\sup_t||z(t)||^2\right)^{1/2}||Z||_{\X}<\infty .
\end{array}
\end{eqnarray*}
The maximal inequality therefore gives zero expectation for the
stochastic integral. To pass to $T$ in the quadratic variation, we use
\begin{eqnarray*}
\begin{array}{ll}
 &\ds \E\int_0^T\en(\theta Z){\rm d}t
 \leq C\E\int_0^T e^{-2c_\varphi \rho}(\nu_n+\rho^2)||Z||^2{\rm d}t
 \leq C_n||Z||_{\X}^2 .
\end{array}
\end{eqnarray*}
Since $(av_x)(1,t)=\theta(1,t)(az_x)(1,t)$, the finite
eigenfunction expansion of $z$ yields
\begin{eqnarray*}
\begin{array}{ll}
 &\ds 0\leq\mathcal J(1,t)\leq C_n\rho e^{-2c_\varphi\rho}||z(t)||^2.
\end{array}
\end{eqnarray*}
For fixed $n$, the estimates for $I$, $B$ and $K$, together with
$\sup\limits_{t<T}\rho^j e^{-c_\varphi\rho}<\infty$, ensure the
integrability of the remaining terms.

\smallskip
\noindent{\bf Step 3.} \textit{Integration of the identity.}
Integrating \eqref{eq:carleman-identity}, taking expectations and
letting $\tau\to 0$, we get that
\begin{eqnarray*}
\begin{array}{ll}
 &\ds\frac12\E\int_G(av_x^2-Av^2)(x,0){\rm d}x
     +\E\int_0^T\mathcal J(1,t){\rm d}t
     +\E\iint_Q\left[(I^2+Bv_x^2+Kv^2)
     +\frac12 a|(\theta Z)_x|^2\right]{\rm d}x{\rm d}t\\\ns
 &\ds =\E\iint_Q\bigl(\theta I\Xi+\frac1 2 A\theta^2Z^2\bigr){\rm d}x{\rm d}t.
\end{array}
\end{eqnarray*}
Use \eqref{eq:space-flux}, \eqref{eq:initial-term}, Lemma~\ref{lem:bulk} and
\begin{eqnarray*}
\begin{array}{ll}
 &\ds \theta I\Xi+\frac12A\theta^2Z^2
 \leq\frac12 I^2+\frac12\theta^2\Xi^2+C\theta^2\rho^2Z^2 .
\end{array}
\end{eqnarray*}
Dropping the nonnegative term involving $a|(\theta Z)_x|^2$
and absorbing the term involving $I^2$ into the left-hand side,
we obtain
\begin{eqnarray}\label{eq:intermediate-carleman}
\begin{array}{ll}
 &\ds\lambda^2\E||\theta(\cdot,0)z(0)||^2
 +\E\iint_Q\bigl(\rho a v_x^2+\rho^2(1+\rho x^{2-\alpha})v^2\bigr){\rm d}x{\rm d}t\\\ns
 &\ds\leq C\E\iint_{Q_1}(\rho a v_x^2+\rho^3v^2){\rm d}x{\rm d}t
       +C\E\iint_Q\theta^2(\Xi^2+\rho^2Z^2){\rm d}x{\rm d}t.
\end{array}
\end{eqnarray}

\smallskip
\noindent{\bf Step 4.} \textit{Local gradient estimate.}
Take $\eta_0\in C_c^\infty(G_2)$ with $0\leq\eta_0\leq1$ and
$\eta_0=1$ on $\overline G_1$. Put $\hat\eta=\eta_0^2$ and $M=\rho\theta^2\hat\eta$.
Then $|\hat\eta_x|^2\leq4||\eta_{0,x}||_{L^\infty}^2\hat\eta$, and
\begin{eqnarray*}
\begin{array}{ll}
 &\ds |M_t|=\hat\eta\theta^2|\rho'+2\rho(\rho'\varphi+\kappa\lambda^2)|
 \leq C\chi_{G_2}\theta^2\rho^3 .
\end{array}
\end{eqnarray*}
For the spatial derivative, $M_x=\rho\theta^2(\hat\eta_x+2\rho\varphi_x\hat\eta)$.
Consequently,
\begin{eqnarray}\label{eq:local-weight-bounds}
\begin{array}{ll}
 \ds\frac{a|M_x|^2}{M}
 =\rho\theta^2a\frac{|\hat\eta_x+2\rho\varphi_x\hat\eta|^2}{\hat\eta}
 \leq 2\rho\theta^2\left(a\frac{|\hat\eta_x|^2}{\hat\eta}
 +4\rho^2\eta\hat\eta\right)\leq C\chi_{G_2}\theta^2\rho^3 .
\end{array}
\end{eqnarray}
Here, the quotients are understood to be zero wherever $\hat\eta=0$. Applying It\^o's formula,
\begin{eqnarray*}
\begin{array}{ll}
 &\ds {\rm d}(Mz^2)
 =\bigl(M_tz^2-2MzLz+2Mz\Xi+MZ^2\bigr){\rm d}t+2MzZ{\rm d}W(t),\\\ns
 &\ds -2\int_G MzLz{\rm d}x
 =2\int_G Ma z_x^2{\rm d}x+2\int_G a M_xzz_x{\rm d}x .
\end{array}
\end{eqnarray*}
The martingale term has mean zero from the fact that
\begin{eqnarray*}
\begin{array}{ll}
 &\ds \E\left(\int_0^T|\ip{Mz}{Z}|^2{\rm d}t\right)^{1/2}
 \leq||M||_{L^\infty(Q)}||z||_{\mathcal H}||Z||_{\X}.
\end{array}
\end{eqnarray*}
Since $M(\cdot,T)=0$, 
\begin{eqnarray*}
\begin{array}{ll}
 \ds\E\int_G M(x,0)z^2(x,0){\rm d}x+\E\iint_Q M(2a z_x^2+Z^2){\rm d}x{\rm d}t
 =-\E\iint_Q(M_t z^2+2a M_xzz_x+2Mz\Xi){\rm d}x{\rm d}t.
\end{array}
\end{eqnarray*}
By Young's inequality, we get that
\begin{eqnarray*}
\begin{array}{ll}
 \ds 2a|M_xzz_x|\leq Ma z_x^2+\frac{a|M_x|^2}{M}z^2,\qquad 2|Mz\Xi|\leq\theta^2\Xi^2+\theta^2\rho^2\hat\eta^2z^2 .
\end{array}
\end{eqnarray*}
Absorb $\E\iint_Q Ma z_x^2{\rm d}x{\rm d}t$ into the left-hand side.
Since $\hat\eta=1$ on $G_1$ and $\rho\geq1$, the bound on $M_t$ and
\eqref{eq:local-weight-bounds} imply
\begin{equation}\label{eq:local-z}
 \E\iint_{Q_1}\theta^2\rho a z_x^2{\rm d}x{\rm d}t
 \leq C\E\iint_{Q_2}\theta^2\rho^3z^2{\rm d}x{\rm d}t
 +C\E\iint_Q\theta^2\Xi^2{\rm d}x{\rm d}t.
\end{equation}

\smallskip
\noindent{\bf Step 5.} \textit{Completion of the proof.}
Since $v=\theta z$ and $a\ell_x^2=\rho^2\eta$, we have
\begin{eqnarray*}
\begin{array}{ll}
 &\ds \rho  a v_x^2=\rho a\theta^2|z_x+\ell_xz|^2
 \leq2\rho a\theta^2z_x^2+C\rho^3\theta^2z^2,\\\ns
 &\ds \rho a\theta^2z_x^2=\rho a|v_x-\ell_xv|^2
 \leq2\rho a v_x^2+C\rho^3x^{2-\alpha}v^2.
\end{array}
\end{eqnarray*}
It follows from the first inequality and \eqref{eq:local-z} that
\begin{eqnarray*}
\begin{array}{ll}
 \ds \E\iint_{Q_1}(\rho a v_x^2+\rho^3v^2){\rm d}x{\rm d}t
 \leq C\E\iint_{Q_2}\theta^2\rho^3z^2{\rm d}x{\rm d}t
 +C\E\iint_Q\theta^2\Xi^2{\rm d}x{\rm d}t.
\end{array}
\end{eqnarray*}
Substituting the above estimate into \eqref{eq:intermediate-carleman}
and using the second inequality, we obtain \eqref{eq:carleman}
for the approximate solution $(z^n,Z^n)$, with a constant $C$
independent of $n$.

Finally, for any fixed $\lambda\geq\lambda_0$, by
\eqref{eq:spectral-limit}, we know that
\begin{eqnarray*}
\begin{array}{ll}
 &\ds \E\iint_Q\theta^2\rho a|(z^n-z)_x|^2{\rm d}x{\rm d}t
 \leq||\theta^2\rho||_{L^\infty(Q)}
 ||z^n-z||_{\mathcal H}^2\longrightarrow0,\\\ns
 &\ds \E||\theta(\cdot,0)(z^n(0)-z(0))||^2
 \leq||\theta(\cdot,0)||_{L^\infty(G)}^2
 ||z^n-z||_{\mathcal H}^2\longrightarrow0.
\end{array}
\end{eqnarray*}
Moreover, $P_n\Xi\to\Xi$ in $\X$. Since
$\theta^2\rho^j\in L^\infty(Q)$ for $0\leq j\leq3$,
we obtain \eqref{eq:carleman} by passing to the limit as $n\to\infty$.
\hfill$\Box$

\section{Null controllability and weighted estimates for the linear systems}
\label{sec:linear-control}

In this section, we establish the null controllability of the forward
and backward linear stochastic degenerate parabolic equations with
nonhomogeneous source terms. We also derive weighted estimates for
the controls and the corresponding solutions, which are essential
for the fixed point arguments in Section~\ref{sec:nonlinear}.

\subsection{The forward system}

We apply Proposition~\ref{prop:carleman} to represent the controlled
state and both controls by a single continuous linear functional.
For $\lambda\geq\lambda_0$, introduce the weights
\begin{eqnarray}\label{eq:source-weights}
\begin{array}{ll}
 w=\theta^2\rho^2(1+\rho x^{2-\alpha}),\qquad 
 w_1=\theta^2\rho^3,\qquad w_2=\theta^2\rho^2 .
\end{array}
\end{eqnarray}
We introduce the following weighted $L^2$ space of source terms
\begin{eqnarray*}
\begin{array}{ll}
 \ds \St=\left\{F\in\X\ \Big|\ 
 \E\iint_Q w^{-1}|F|^2{\rm d}x{\rm d}t<+\infty\right\},
\end{array}
\end{eqnarray*}
endowed with the norm
\begin{eqnarray*}
\begin{array}{ll}
 \ds ||F||_{\St}
 =\left(\E\iint_Q w^{-1}|F|^2{\rm d}x{\rm d}t\right)^{1/2}.
\end{array}
\end{eqnarray*}
The three weights are bounded and positive in $Q$. Thus,
$F\mapsto w^{-1/2}F$ is an isometry from $\St$ onto $\X$ with inverse
$h\mapsto w^{1/2}h$. In particular, $\St$ is complete.
For later use set
\begin{equation}\label{eq:endpoint-constant}
 d_\lambda=\lambda^{-1}||\theta(\cdot,0)^{-1}||_{L^\infty}
 =\lambda^{-1}\exp\bigl(\lambda||\varphi||_{L^\infty}+\kappa\lambda^2T\bigr).
\end{equation}

The following proposition provides a linear choice of the state
and controls with the weighted bound needed in
Section~\ref{sec:nonlinear}.
\begin{proposition}\label{prop:forward-linear}
Let $\lambda\geq\lambda_0$. For any $(y_0,F)\in H\times\St$,
there exist controls $(u_1,U)\in\X_2\times\X$ such that the solution
$y\in\mathcal H$ of
\begin{eqnarray}\label{eq:forward-source}
\left\{
\begin{array}{ll}
{\rm d}y-(x^\alpha y_x)_x{\rm d}t=(F+\chi_{G_2}u_1){\rm d}t
   +U{\rm d}W(t) &\text{ in }Q,\\\ns
\left\{
\begin{array}{ll}
y(0,t)=0 &\mbox{ if }0\leq\alpha<1,\\ \ns\ds
\big(x^\alpha y_x\big)(0,t)=0 &\mbox{ if }1\leq\alpha<2
\end{array}
\right.
&\mbox{ on }(0, T),\\ \ns\ds
 y(1,t)=0 &\text{ on }(0,T),\\\ns\ds
 y(x,0)=y_0(x) &\text{ in }(0,1),
 \end{array}
\right.
\end{eqnarray}
satisfies $y(T)=0$ in $H$, $\mathbb P$-a.s.
The triple $(y,u_1,U)$ can be chosen linearly in $(y_0,F)$ so that
\begin{eqnarray}\label{eq:forward-weighted}
\begin{array}{ll}
 \ds \E\iint_Q\theta^{-2}|y|^2{\rm d}x{\rm d}t+
 \E\iint_{Q_2}w_1^{-1}|u_1|^2{\rm d}x{\rm d}t+
 \E\iint_Q w_2^{-1}|U|^2{\rm d}x{\rm d}t
 \leq C\bigl(d_\lambda^2||y_0||^2+||F||_{\St}^2\bigr).
\end{array}
\end{eqnarray}
\end{proposition}

\noindent{{\bf Proof.}}
For $(z_T,\Xi)\in H_T\times\X$, let $(z,Z)$ solve
\eqref{eq:linear-backward-prelim}. Define a map into
$\mathcal K_+=\X\times\X_2\times\X$ by
\begin{equation*}
 \mathcal T_+(z_T,\Xi)
 =\bigl(\theta\Xi,\sqrt{w_1}z|_{Q_2},\sqrt{w_2}Z\bigr).
\end{equation*}
On $\operatorname{Ran}\mathcal T_+$, define
\begin{equation*}
 \Lambda_+(\mathcal T_+(z_T,\Xi))
 =-\E\ip{y_0}{z(0)}-\E\iint_Q Fz{\rm d}x{\rm d}t.
\end{equation*}
By the Cauchy--Schwarz inequality, we have
\begin{eqnarray*}
\begin{array}{ll}
 &\ds \left|\E\iint_Q Fz{\rm d}x{\rm d}t\right|
 \leq||w^{-1/2}F||_{\X}||\sqrt w z||_{\X}.
\end{array}
\end{eqnarray*}
Combining the above inequality with
\eqref{eq:endpoint-constant} and \eqref{eq:carleman},
we obtain
\begin{eqnarray*}
\begin{array}{ll}
 \ds |\Lambda_+(\mathcal T_+(z_T,\Xi))|
 &\ds\leq d_\lambda||y_0|| \lambda||\theta(\cdot,0)z(0)||_{L^2(G)}
           +||F||_{\St}||\sqrt w z||_{\X}\\\ns
 &\ds \leq C\bigl(d_\lambda^2||y_0||_{L^2(G)}^2+||F||_{\St}^2\bigr)^{1/2}
                 ||\mathcal T_+(z_T,\Xi)||_{\mathcal K_+}.
\end{array}
\end{eqnarray*}
It follows that $\Lambda_+$ is a well-defined bounded linear
functional on $\operatorname{Ran}\mathcal T_+$ and admits
a unique continuous extension to
$\mathcal R_+=\overline{\operatorname{Ran}\mathcal T_+}$.
By the Riesz representation theorem, there exists a unique
$U^+=(U_0^+,U_1^+,U_2^+)\in\mathcal R_+$
representing $\Lambda_+$. Set
\begin{eqnarray*}
\begin{array}{ll}
 \ds \bar y=\theta U_0^+,\qquad u_1=\sqrt{w_1}U_1^+,\qquad
 U=\sqrt{w_2}U_2^+ .
\end{array}
\end{eqnarray*}
By the definitions of $\mathcal T_+$ and $\Lambda_+$,
the Riesz representation formula reads
\begin{equation}\label{eq:riesz-f}
 \E\iint_Q(\bar y\Xi+\chi_{G_2}u_1z+UZ){\rm d}x{\rm d}t
 =-\E\ip{y_0}{z(0)}-\E\iint_Q Fz{\rm d}x{\rm d}t .
\end{equation}
Moreover, by the isometric property of the Riesz representation,
\begin{eqnarray*}
\begin{array}{ll}
 \ds||\theta^{-1}\bar y||_{\X}^2+
 ||w_1^{-1/2}u_1||_{\X_2}^2+||w_2^{-1/2}U||_{\X}^2
 =||U^+||_{\mathcal K_+}^2=||\Lambda_+||_{\mathcal R_+^*}^2.
\end{array}
\end{eqnarray*}
Since the weight functions are bounded, we have
$\bar y\in\X$ and $(u_1,U)\in\X_2\times\X$.
Let $y$ be the solution of \eqref{eq:forward-source}.
It follows from \eqref{eq:duality} and \eqref{eq:riesz-f} that
\begin{eqnarray*}
\begin{array}{ll}
 \ds \E\ip{y(T)}{z_T}
 =\E\ip{y_0}{z(0)}
    +\E\iint_Q(y\Xi+Fz+\chi_{G_2}u_1z+UZ){\rm d}x{\rm d}t
 =\E\iint_Q(y-\bar y)\Xi{\rm d}x{\rm d}t.
\end{array}
\end{eqnarray*}
Taking $(z_T,\Xi)=(0,y-\bar y)$ and $(y(T),0)$
in the above identity, respectively, we obtain
\begin{eqnarray*}
\begin{array}{ll}
 \ds ||y-\bar y||_{\X}^2=0,\qquad
 ||y(T)||_{H_T}^2=0.
\end{array}
\end{eqnarray*}
Consequently, $y=\bar y$ in $\X$ and $y(T)=0$,
$\mathbb P$-a.s.
The desired estimate \eqref{eq:forward-weighted}
follows from the norm identity and the estimate for $\Lambda_+$.
Finally, since $\mathcal R_+$ is independent of $(y_0,F)$
and $\Lambda_+$ depends linearly on $(y_0,F)$,
so does its Riesz representative.
Therefore, $(y,u_1,U)$ can be chosen linearly in $(y_0,F)$.
\hfill$\Box$

\subsection{The backward system}

In this subsection, we study the null controllability of the backward
linear stochastic degenerate parabolic equation with a nonhomogeneous
source term. To this end, we first introduce the following weight
functions by reversing the time variable in the Carleman estimate
established in Section~\ref{sec:carleman}.

Set
\begin{eqnarray*}
\begin{array}{ll}
 \ds \wh\gamma(t)=\gamma(T-t),\qquad  \wh \rho(t)=\lambda\wh\gamma(t).
\end{array}
\end{eqnarray*}
Accordingly, we define
\begin{eqnarray*}
\begin{array}{ll}
 &\ds \wh\theta(x,t)=\theta(x,T-t)
 =e^{\wh \rho(t)\varphi(x)-\kappa\lambda^2t}.
\end{array}
\end{eqnarray*}
Let $R(x,t)=1+\wh \rho(t)x^{2-\alpha}$ and put
\begin{eqnarray*}
\begin{array}{ll}
 &\ds \wh w(x,t)=\wh\theta^2(x,t)\wh \rho^2(t)R(x,t).
\end{array}
\end{eqnarray*}

Similarly to the forward case, we introduce the following weighted
$L^2$ space of source terms
\begin{eqnarray*}
\begin{array}{ll}
 &\ds \wh{\St}=\left\{F\in\X\ \Big|\
 \E\iint_Q \wh w^{-1}|F|^2{\rm d}x{\rm d}t<+\infty\right\},
\end{array}
\end{eqnarray*}
endowed with the norm
\begin{eqnarray*}
\begin{array}{ll}
 &\ds ||F||_{\wh{\St}}
 =\left(\E\iint_Q
 \frac{\wh\theta^{-2}}{\wh \rho^2R}|F|^2{\rm d}x{\rm d}t\right)^{1/2}.
\end{array}
\end{eqnarray*}
It is easy to see that $\wh{\St}$ is a Hilbert space, since the mapping
$F\mapsto\wh w^{-1/2}F$ is an isometry from $\wh{\St}$ onto $\X$.

The next estimate concerns the state $z$ and the control $v_1$.

\begin{proposition}\label{prop:backward-linear}
Let $\lambda\geq\lambda_0$. For any $(z_T,F)\in H_T\times\wh{\St}$,
there exists a control $v_1\in\X_2$ such that the solution
$(z,Z)\in\mathcal H\times\X$ of
\begin{eqnarray}\label{eq:backward-source}
\left\{
\begin{array}{ll}
{\rm d}z+(x^\alpha z_x)_x{\rm d}t=(F+\chi_{G_2}v_1){\rm d}t
   +Z{\rm d}W(t) &\text{ in }Q,\\\ns
\left\{
\begin{array}{ll}
z(0,t)=0 &\mbox{ if }0\leq\alpha<1,\\ \ns\ds
\big(x^\alpha z_x\big)(0,t)=0 &\mbox{ if }1\leq\alpha<2
\end{array}
\right.
&\mbox{ on }(0, T),\\ \ns\ds
 z(1,t)=0 &\text{ on }(0,T),\\\ns\ds
 z(x,T)=z_T(x) &\text{ in }(0,1),
 \end{array}
\right.
\end{eqnarray}
satisfies $z(0)=0$ in $H$, $\mathbb P$-a.s.
The triple $(z,Z,v_1)$ can be chosen linearly in $(z_T,F)$ so that
\begin{eqnarray}\label{eq:backward-weighted}
\begin{array}{ll}
 \ds\E\iint_Q\wh\theta^{-2}|z|^2{\rm d}x{\rm d}t
 +\E\iint_{Q_2}\wh\theta^{-2}\wh \rho^{-3}|v_1|^2{\rm d}x{\rm d}t
 \leq C\bigl(d_\lambda^2||z_T||_{H_T}^2+||F||_{\wh{\St}}^2\bigr).
\end{array}
\end{eqnarray}
\end{proposition}

\noindent{\bf Proof.}
For any $\psi_0\in L^2(G)$ and $\Xi\in\X$, consider the following
adjoint equation of \eqref{eq:backward-source}
\begin{eqnarray*}
\left\{
\begin{array}{ll}
 \psi_t-(x^\alpha\psi_x)_x=\Xi&\text{ in }Q,\\\ns
 \trzero{\psi}&\text{ on }(0,T),\\\ns
 \psi(1,t)=0&\text{ on }(0,T),\\\ns
 \psi(x,0)=\psi_0(x)&\text{ in }(0,1).
\end{array}
\right.
\end{eqnarray*}
For a.e. $\omega\in \Omega$, $\psi(\omega,\cdot)\in L^2(0,T;V)$ and
$\psi_t(\omega,\cdot)=L\psi(\omega,\cdot)+\Xi(\omega,\cdot)\in L^2(0,T;V^*)$,
where $\Xi(\omega,\cdot)$ is treated as a deterministic source term for each fixed $\omega$. 
Setting
$\widetilde{\psi}(\omega,x,t) := \psi(\omega,x,T-t)$, we have
\begin{eqnarray*}
\begin{array}{ll}
\ds\widetilde\psi_t(\omega,\cdot)+L\widetilde\psi(\omega,\cdot)=(-\psi_t+L\psi)(\omega,\cdot,T-t)=-\Xi(\omega,\cdot,T-t),\qquad 
\widetilde\psi(\omega,\cdot,T)=\psi_0 .
\end{array}
\end{eqnarray*}
We apply Proposition~\ref{prop:carleman} pathwise to this time-reversed equation with zero martingale integrand. Returning to the original time variable and taking expectations, we obtain
\begin{eqnarray}\label{eq:reflected-carleman}
\begin{array}{ll}
 &\ds \lambda^2\E||\wh\theta(\cdot,T)\psi(T)||^2+
 \E\iint_Q\bigl(\wh w|\psi|^2+\wh\theta^2\wh \rho a|\psi_x|^2\bigr){\rm d}x{\rm d}t\\\ns
 &\ds \leq C\left(\E\iint_Q\wh\theta^2|\Xi|^2{\rm d}x{\rm d}t+
          \E\iint_{Q_2}\wh\theta^2\wh \rho^3|\psi|^2{\rm d}x{\rm d}t\right).
\end{array}
\end{eqnarray}
For the original adapted processes, define
\begin{eqnarray*}
\begin{array}{ll}
 &\ds \mathcal T_-(\psi_0,\Xi)
 =\bigl(\wh\theta\Xi,\wh\theta\wh \rho^{3/2}\psi|_{Q_2}\bigr)
 \in\mathcal K_-=\X\times\X_2 .
\end{array}
\end{eqnarray*}
The corresponding functional is
\begin{eqnarray*}
\begin{array}{ll}
 &\ds \Lambda_-(\mathcal T_-(\psi_0,\Xi))
 =\E\ip{z_T}{\psi(T)}-\E\iint_Q F\psi{\rm d}x{\rm d}t .
\end{array}
\end{eqnarray*}
One can see that $\wh\theta(\cdot,T)=\theta(\cdot,0)$ and
\begin{eqnarray*}
\begin{array}{ll}
 &\ds \left|\E\iint_Q F\psi{\rm d}x{\rm d}t\right|
 \leq ||F||_{\wh{\St}}||\sqrt{\wh w}\psi||_{\X}.
\end{array}
\end{eqnarray*}
Hence, by \eqref{eq:reflected-carleman}, we can obtain
\begin{eqnarray*}
\begin{array}{ll}
 \ds |\Lambda_-(\mathcal T_-(\psi_0,\Xi))|
 &\ds\leq d_\lambda||z_T||_{H_T} \lambda||\wh\theta(\cdot,T)\psi(T)||_{H_T}
       +||F||_{\wh{\St}}||\sqrt{\wh w} \psi||_{\X}\\\ns
 &\ds\leq C\bigl(d_\lambda^2||z_T||_{H_T}^2+||F||_{\wh{\St}}^2\bigr)^{1/2}
                     ||\mathcal T_-(\psi_0,\Xi)||_{\mathcal K_-}.
\end{array}
\end{eqnarray*}
This bound gives a well-defined continuous functional on
$\mathcal R_-=\overline{\operatorname{Ran}\mathcal T_-}$ by extension.
Let $(U_0^-,U_1^-)$ be its Riesz representative.
Define
\begin{eqnarray*}
\begin{array}{ll}
 \ds\bar z=\wh\theta U_0^-,\qquad v_1=\wh\theta\wh \rho^{3/2}U_1^-.
\end{array}
\end{eqnarray*}
The representation formula becomes
\begin{equation}\label{eq:riesz-b}
 \E\iint_Q(\bar z\Xi+\chi_{G_2}v_1\psi){\rm d}x{\rm d}t
 =\E\ip{z_T}{\psi(T)}-\E\iint_Q F\psi{\rm d}x{\rm d}t .
\end{equation}
The norm of the representative satisfies
\begin{eqnarray*}
\begin{array}{ll}
 &\ds \E\iint_Q\wh\theta^{-2}|\bar z|^2{\rm d}x{\rm d}t+
 \E\iint_{Q_2}\wh\theta^{-2}\wh \rho^{-3}|v_1|^2{\rm d}x{\rm d}t
 =||\Lambda_-||_{\mathcal R_-^*}^2 .
\end{array}
\end{eqnarray*}
Since the multipliers are bounded, $v_1\in\X_2$ and $\bar z\in\X$.
Let $(z,Z)$ be the solution of \eqref{eq:backward-source}.
Use \eqref{eq:duality} with forward solution $\psi$ and backward
solution $z$. Since the martingale part of $\psi$ vanishes,
the product contains no quadratic covariation. By \eqref{eq:riesz-b},
\begin{eqnarray*}
\begin{array}{ll}
 \ds \E\ip{z(0)}{\psi_0}
 =\E\ip{z_T}{\psi(T)}
     -\E\iint_Q(z\Xi+F\psi+\chi_{G_2}v_1\psi){\rm d}x{\rm d}t
=\E\iint_Q(\bar z-z)\Xi{\rm d}x{\rm d}t.
\end{array}
\end{eqnarray*}
Taking $(\psi_0,\Xi)=(0,\bar z-z)$ gives
$||z-\bar z||_{\X}^2=0$.
Since $\mathcal F_0$ is trivial, $z(0)$ is deterministic up to a
null set. Thus, we may take $(\psi_0,\Xi)=(z(0),0)$ to obtain
$||z(0)||_{L^2(G)}^2=0$.
This proves \eqref{eq:backward-weighted}. By construction,
$(z,Z,v_1)$ depends linearly on $(z_T,F)$.
\hfill$\Box$

\subsection{A weighted estimate}

In view of the dependence of $\widetilde f$ on $Z$ in \eqref{1b},
the fixed point argument requires an additional weighted estimate
for $Z$. To this end, we apply It\^o's formula with a suitable
weight function to derive the following result.

\begin{lemma}\label{lem:Y}
There exists a constant $C>0$ such that, for any
$\lambda\geq\lambda_0$ and $(z_T,F)\in H_T\times\wh{\St}$,
the triple $(z,Z,v_1)$ constructed in the proof of
Proposition~{\rm\ref{prop:backward-linear}} satisfies
\begin{eqnarray}\label{eq:Y-weighted}
\begin{array}{ll}
 \ds \E\iint_Q \frac{\wh\theta^{-2}}{\wh\rho\wh\gamma^{1/4}R}
 (|Z|^2+a|z_x|^2){\rm d}x{\rm d}t
 \leq C\bigl((1+\lambda)d_\lambda^2||z_T||_{H_T}^2+
 ||F||_{\wh{\St}}^2\bigr).
\end{array}
\end{eqnarray}
\end{lemma}

\noindent{\bf Proof.}
Fix $0<\varepsilon<T$ and write $Q^\varepsilon=G\times(\varepsilon,T)$.
Define
\begin{equation}\label{eq:def-N}
 N=\frac{\wh\theta^{-2}}{\wh \rho\wh\gamma^{1/4}R}.
\end{equation}
Since $\wh\rho'\leq0$ and $R_t=\wh\rho'x^{2-\alpha}$,
it follows from
$\log N=-2\wh\rho\varphi+2\kappa\lambda^2t-\log\wh\rho
-\frac14\log\wh\gamma-\log R$ that
\begin{eqnarray*}
\begin{array}{ll}
 &\ds \frac{N_t}{N}=-2\varphi\wh \rho'+2\kappa\lambda^2
   -\frac54\frac{\wh \rho'}{\wh \rho}-\frac{\wh \rho'x^{2-\alpha}}{R}.
\end{array}
\end{eqnarray*}
The last three terms are nonnegative. Hence, with
$(N_t)_-=\max\{-N_t,0\}$, we have
\begin{eqnarray}\label{eq:B-t}
\begin{array}{ll}
 &\ds (N_t)_-
 \leq 2||\varphi||_{L^\infty}|\wh \rho'|N
 \leq C\lambda\wh\gamma^{5/4}N=C \wh\theta^{-2}/R\leq C \wh\theta^{-2} .
\end{array}
\end{eqnarray}
For the spatial derivative we use
$a|(x^{2-\alpha})_x|^2=(2-\alpha)^2x^{2-\alpha}$ and
\begin{eqnarray*}
\begin{array}{ll}
 &\ds \frac{N_x}{N}=-2\wh \rho\varphi_x-\frac{\wh \rho(x^{2-\alpha})_x}{R}.
\end{array}
\end{eqnarray*}
By \eqref{eq:b-properties} and $\wh \rho x^{2-\alpha}\leq R$,
\begin{eqnarray}\label{eq:B-x}
\begin{array}{ll}
 \ds \frac{a|N_x|^2}{N}
 \leq 8N\wh \rho^2\eta+2N\frac{\wh \rho^2 a|(x^{2-\alpha})_x|^2}{R^2}
 \leq C\wh\theta^{-2}\left(\frac{\wh \rho x^{2-\alpha}}{\wh\gamma^{1/4}R}
           +\frac{\wh \rho x^{2-\alpha}}{\wh\gamma^{1/4}R^3}\right)\leq C \wh\theta^{-2} .
\end{array}
\end{eqnarray}
As $x^{2-\alpha}\geq r_*:=x_3^{2-\alpha}>0$ on $G_2$, $R\geq r_*\wh \rho$
there. In particular,
\begin{equation}\label{eq:B-source}
 \frac{N^2}{ \wh\theta^{-2}}=\frac{ \wh\theta^{-2}}{\wh \rho^2\wh\gamma^{1/2}R^2}
 \leq\begin{cases}
    \wh\theta^{-2}/(\wh \rho^2R)&\text{in }Q,\\
   r_*^{-2} \wh\theta^{-2}/\wh \rho^4\leq r_*^{-2} \wh\theta^{-2}/\wh \rho^3 &\text{in }Q_2.
 \end{cases}
\end{equation}
The second bound uses the positive distance of $G_2$ from $x=0$.

For fixed $\lambda,\varepsilon$,
$N,N_t,\sqrt a N_x\in L^\infty(Q^\varepsilon)$ and
\begin{eqnarray*}
\begin{array}{ll}
 &\ds \en(Nv)\leq 2||N||_{L^\infty}^2\en(v)
              +2||\sqrt a N_x||_{L^\infty}^2||v||^2 .
\end{array}
\end{eqnarray*}
Thus, $Nv\in V$ for every $v\in V$. Let $D_F=F+\chi_{G_2}v_1$.
For $z^n=P_nz$ and $Z^n=P_nZ$, we have
\begin{eqnarray*}
\begin{array}{ll}
 &\ds {\rm d}z^n=(-Lz^n+P_nD_F){\rm d}t+Z^n{\rm d}W(t).
\end{array}
\end{eqnarray*}
On $[\varepsilon,T]$ the finite-dimensional product formula gives
\begin{eqnarray*}
\begin{array}{ll}
 &\ds {\rm d}\ip{Nz^n}{z^n}
 =\bigl(\ip{N_t z^n}{z^n}
    +2\ip{-Lz^n}{Nz^n}+2\ip{P_nD_F}{Nz^n}+\ip{NZ^n}{Z^n}\bigr){\rm d}t\\\ns
 &\ds \qquad\qquad\qquad+2\ip{Nz^n}{Z^n}{\rm d}W(t),\\\ns
 &\ds \ip{-Lz^n}{Nz^n}
 =\int_G a(z^n)_x(Nz^n)_x{\rm d}x
 =\int_G\bigl(Na|(z^n)_x|^2+aN_xz^n(z^n)_x\bigr){\rm d}x .
\end{array}
\end{eqnarray*}
The stochastic integral has mean zero. Indeed,
\begin{eqnarray*}
\begin{array}{ll}
 \ds \E\left(\int_\varepsilon^T 4|\ip{Nz^n}{Z^n}|^2{\rm d}t\right)^{1/2}
 \leq 2||N||_{L^\infty(Q^\varepsilon)}
 \left(\E\sup_{\varepsilon\leq t\leq T}||z^n(t)||^2\right)^{1/2}
 ||Z^n||_{\X}<\infty.
\end{array}
\end{eqnarray*}
For the mixed term, we have
\begin{eqnarray*}
\begin{array}{ll}
 &\ds \E\iint_{Q^\varepsilon} a|N_x|
    |z^n(z^n)_x-zz_x|{\rm d}x{\rm d}t\\\ns
 &\ds\leq||\sqrt a N_x||_{L^\infty}
 \bigl(||z^n-z||_{\X}||z^n||_{\mathcal H}+||z||_{\X}||z^n-z||_{\mathcal H}\bigr)
 \longrightarrow0 .
\end{array}
\end{eqnarray*}
For the projected source, we obtain
\begin{eqnarray*}
\begin{array}{ll}
 &\ds\left|\E\int_\varepsilon^T
 \bigl(\ip{P_nD_F}{Nz^n}-\ip{D_F}{Nz}\bigr){\rm d}t\right|\\\ns
 &\ds\quad\leq||N||_{L^\infty(Q^\varepsilon)}
 \bigl(||P_nD_F-D_F||_{\X}||z^n||_{\X}
       +||D_F||_{\X}||z^n-z||_{\X}\bigr)\longrightarrow0.
\end{array}
\end{eqnarray*}
For the quadratic variation, it follows that
\begin{eqnarray*}
\begin{array}{ll}
 \ds\E\iint_{Q^\varepsilon}N\bigl||Z^n|^2-|Z|^2\bigr|{\rm d}x{\rm d}t
 \leq||N||_{L^\infty(Q^\varepsilon)}
 ||Z^n-Z||_{\X}(||Z^n||_{\X}+||Z||_{\X})\longrightarrow0.
\end{array}
\end{eqnarray*}
For fixed $\varepsilon>0$, the remaining terms converge by
\eqref{eq:spectral-limit} and the boundedness of $N$ and $N_t$. Integrating and passing to the
limit in $n$,
\begin{eqnarray}\label{eq:weighted-ito-z}
\begin{array}{ll}
 &\ds \E\iint_{Q^\varepsilon} N(|Z|^2+2a|z_x|^2){\rm d}x{\rm d}t\\\ns
 &\ds \quad =\E\int_G N(x,T)|z_T|^2{\rm d}x
       -\E\int_G N(x,\varepsilon)|z(x,\varepsilon)|^2{\rm d}x
       -\E\iint_{Q^\varepsilon}
     (N_t|z|^2+2aN_xzz_x+2NzD_F){\rm d}x{\rm d}t.
\end{array}
\end{eqnarray}
Since the second term on the right-hand side of
\eqref{eq:weighted-ito-z} is nonpositive, it suffices to estimate
the remaining terms. To this end, we use the following inequalities
\begin{eqnarray*}
\begin{array}{ll}
 &\ds 2a|N_xzz_x|\leq Na|z_x|^2+\frac{a|N_x|^2}{N}|z|^2,\\\ns
 &\ds 2|NzD_F|\leq2 \wh\theta^{-2}|z|^2+\frac{N^2}{ \wh\theta^{-2}}
                  (|F|^2+\chi_{G_2}|v_1|^2),\\\ns
 &\ds ||N(\cdot,T)||_{L^\infty}
 \leq\lambda^{-1}||\theta(\cdot,0)^{-1}||_{L^\infty}^2
 =\lambda d_\lambda^2 .
\end{array}
\end{eqnarray*}
By \eqref{eq:B-t}--\eqref{eq:B-source} and \eqref{eq:backward-weighted},
\begin{eqnarray*}
\begin{array}{ll}
 &\ds \E\iint_{Q^\varepsilon}N(|Z|^2+a|z_x|^2){\rm d}x{\rm d}t\\\ns
 &\ds \quad\leq\lambda d_\lambda^2||z_T||_{H_T}^2+
 C\E\iint_Q\wh\theta^{-2}|z|^2{\rm d}x{\rm d}t+C||F||_{\wh{\St}}^2
  +C\E\iint_{Q_2} \wh\theta^{-2}\wh \rho^{-3}|v_1|^2{\rm d}x{\rm d}t\\\ns
 &\ds \quad\leq C\bigl((1+\lambda)d_\lambda^2||z_T||_{H_T}^2+ ||F||_{\wh{\St}}^2\bigr).
\end{array}
\end{eqnarray*}
The right-hand side is independent of $\varepsilon$.
Monotone convergence as $\varepsilon\to0$ proves \eqref{eq:Y-weighted}.
\hfill$\Box$

\section{Proofs of the null controllability theorems}\label{sec:nonlinear}

In this section, we prove Theorems~\ref{thm:forward} and
\ref{thm:backward} by combining the weighted estimates established
in Section~\ref{sec:linear-control} with the Banach fixed point
theorem.

Let $E_{20}\colon\X_2\to\X_0$ denote the extension by zero from
$G_2$ to $G_0$. For any $u\in\X_2$,
\begin{eqnarray*}
\begin{array}{ll}
 &\ds ||E_{20}u||_{\X_0}^2=\E\iint_{Q_2}|u|^2{\rm d}x{\rm d}t
 =||u||_{\X_2}^2.
\end{array}
\end{eqnarray*}
Hence, $E_{20}u$ is an admissible control satisfying
\begin{eqnarray*}
\begin{array}{ll}
 &\ds \chi_{G_0}E_{20}u=\chi_{G_2}u\quad\text{in }Q.
\end{array}
\end{eqnarray*}

\noindent{\bf Proof of Theorem {\rm\ref{thm:forward}.}}
Fix $y_0$ and denote the linear selection of
Proposition~\ref{prop:forward-linear} by
$(y_F,u_{1,F},U_F)=\mathcal L_+(y_0,F)$. We seek a fixed point
of the map
\begin{eqnarray*}
\begin{array}{ll}
 &\ds \mathcal N_+(F)(x,t)=f(t,x,y_F(x,t)).
\end{array}
\end{eqnarray*}
By \eqref{eq:source-weights},
\begin{eqnarray*}
\begin{array}{ll}
 &\ds \frac{w^{-1}}{\theta^{-2}}=\frac1{\rho^2(1+\rho x^{2-\alpha})}\leq\lambda^{-2}.
\end{array}
\end{eqnarray*}
Since $f(0)=0$, \eqref{eq:forward-weighted} implies
\begin{eqnarray*}
\begin{array}{ll}
 \ds ||\mathcal N_+(F)||_{\St}^2
 \leq L_f^2\lambda^{-2}\E\iint_Q\theta^{-2}|y_F|^2{\rm d}x{\rm d}t
  \leq C L_f^2\lambda^{-2}
        (d_\lambda^2||y_0||_{L^2(G)}^2+||F||_{\St}^2)<\infty .
\end{array}
\end{eqnarray*}
For $F_1,F_2\in\St$, let $\delta F=F_1-F_2$. By linearity,
\begin{eqnarray*}
\begin{array}{ll}
 \ds (\delta y,\delta u_1,\delta U)
 =\mathcal L_+(y_0,F_1)-\mathcal L_+(y_0,F_2)
 =\mathcal L_+(0,\delta F).
\end{array}
\end{eqnarray*}
Thus,
\begin{eqnarray}\label{eq:forward-contraction}
\begin{array}{ll}
 \ds ||\mathcal N_+(F_1)-\mathcal N_+(F_2)||_{\St}^2
 \leq L_f^2\lambda^{-2}\E\iint_Q\theta^{-2}|\delta y|^2{\rm d}x{\rm d}t
 \leq C L_f^2\lambda^{-2}||\delta F||_{\St}^2 .
\end{array}
\end{eqnarray}
Choose $\lambda\geq\lambda_0$ so that $C L_f^2\lambda^{-2}\leq1/4$.
By \eqref{eq:forward-contraction}, $\mathcal N_+$ is a
contraction on the complete space $\St$. The Banach fixed
point theorem ensures the existence of a unique
$F_*\in\St$ such that $F_*=\mathcal N_+(F_*)$.
Set $y=y_{F_*}$ and choose the controls
\begin{eqnarray*}
\begin{array}{ll}
 \ds u_1=E_{20}u_{1,F_*},\qquad u_2=U_{F_*}-g(t,x,y).
\end{array}
\end{eqnarray*}
These processes are progressively measurable and satisfy
\begin{eqnarray*}
\begin{array}{ll}
 &\ds ||u_2||_{\X}^2\leq2||U_{F_*}||_{\X}^2+
               4||g(0)||_{\X}^2+4L_g^2||y||_{\X}^2<\infty .
\end{array}
\end{eqnarray*}
By the fixed point identity and the definition of the controls,
$$
 F_*+\chi_{G_2}u_{1,F_*}=f(t,x,y)+\chi_{G_0}u_1,\qquad
 U_{F_*}=g(t,x,y)+u_2.
$$
Thus \eqref{eq:forward-source} coincides with \eqref{1a}
for these controls. Uniqueness follows from
Proposition~\ref{prop:semilinear-wp}, and $y(T)=0$ almost
surely by Proposition~\ref{prop:forward-linear}.
\hfill$\Box$

\ms

For the backward equation, the source depends on both components of
the solution. Lemma~\ref{lem:Y} supplies the second weight needed to
estimate their differences.

\ms

\noindent{\bf Proof of Theorem {\rm\ref{thm:backward}.}}
Fix $z_T$ and write $(z_F,Z_F,v_{1,F})=\mathcal L_-(z_T,F)$
for the selection in Proposition~\ref{prop:backward-linear}.
Define $\mathcal N_-(F)=\tF(t,x,z_F,Z_F)$.
The ratio for the state is
\begin{eqnarray*}
\begin{array}{ll}
 &\ds \frac{\wh w^{-1}}{\wh\theta^{-2}}=\frac1{\wh \rho^2R}\leq\lambda^{-2}.
\end{array}
\end{eqnarray*}
For the martingale integrand, \eqref{eq:def-N} gives
\begin{equation*}
 \frac{\wh w^{-1}}{N}
 =\frac{\wh\gamma^{1/4}}{\wh \rho}
 =\frac{1}{\lambda\wh\gamma^{3/4}}\leq\lambda^{-1}.
\end{equation*}
Since $\tF(0,0)=0$, \eqref{eq:backward-weighted} and
\eqref{eq:Y-weighted} yield
\begin{eqnarray*}
\begin{array}{ll}
 \ds ||\mathcal N_-(F)||_{\wh{\St}}^2
 &\ds\leq2L_b^2\E\iint_Q
    \bigl(\lambda^{-2} \wh\theta^{-2}|z_F|^2+\lambda^{-1}N|Z_F|^2\bigr){\rm d}x{\rm d}t\\\ns
 &\ds\leq C L_b^2\lambda^{-1}
     \bigl((1+\lambda)d_\lambda^2||z_T||_{H_T}^2+
                      ||F||_{\wh{\St}}^2\bigr)<\infty.
\end{array}
\end{eqnarray*}
For two sources,
\begin{eqnarray*}
\begin{array}{ll}
 &\ds (\delta z,\delta Z,\delta v_1)
 =\mathcal L_-(z_T,F_1)-\mathcal L_-(z_T,F_2)
 =\mathcal L_-(0,F_1-F_2).
\end{array}
\end{eqnarray*}
In particular the terminal term in \eqref{eq:Y-weighted} vanishes.
Hence,
\begin{eqnarray}\label{eq:backward-contraction}
\begin{array}{ll}
 \ds||\mathcal N_-(F_1)-\mathcal N_-(F_2)||_{\wh{\St}}^2
 &\ds\leq 2L_b^2\E\iint_Q\bigl(\lambda^{-2}\wh\theta^{-2}|\delta z|^2
 +\lambda^{-1}N|\delta Z|^2\bigr){\rm d}x{\rm d}t\\\ns
 &\ds\leq C L_b^2\lambda^{-1}||F_1-F_2||_{\wh{\St}}^2 .
\end{array}
\end{eqnarray}
Choose $\lambda\geq\lambda_0$ with $C L_b^2\lambda^{-1}\leq1/4$.
By \eqref{eq:backward-contraction} the map $\mathcal N_-$ is a
contraction on the complete space $\wh{\St}$. Its unique fixed point
satisfies
\begin{eqnarray*}
\begin{array}{ll}
 &\ds F_*=\mathcal N_-(F_*)=\tF(t,x,z_{F_*},Z_{F_*}).
\end{array}
\end{eqnarray*}
Set $(z,Z)=(z_{F_*},Z_{F_*})$ and $v_1=E_{20}v_{1,F_*}$. Then,
\begin{eqnarray*}
\begin{array}{ll}
 &\ds F_*+\chi_{G_2}v_{1,F_*}=\tF(t,x,z,Z)+\chi_{G_0}v_1 .
\end{array}
\end{eqnarray*}
Consequently \eqref{eq:backward-source} coincides with \eqref{1b}
for this control. Proposition~\ref{prop:backward-linear} gives
$z(0)=0$ in $H$, $\mathbb P$-a.s.
\hfill$\Box$

\end{document}